\documentclass[hidelinks,onefignum,onetabnum]{siamart251216}

\usepackage{amsmath}
\usepackage{amssymb}
\usepackage{amsfonts}
\usepackage{bm}
\usepackage{booktabs}
\usepackage{longtable}
\makeatletter
\long\def\LT@makecaption#1#2#3{%
  \LT@mcol\LT@cols c{\hbox to\z@{\hss\parbox[t]\LTcapwidth{%
    \def\@captype{table}\@makecaption{#1{#2}}{#3}}\hss}}}
\makeatother
\usepackage{graphicx}
\usepackage{needspace}
\usepackage{placeins}
\usepackage{enumitem}

\newsiamthm{Def}{Definition}
\newsiamthm{thm}{Theorem}
\newsiamthm{lem}{Lemma}
\newsiamthm{cor}{Corollary}
\newsiamthm{prop}{Proposition}
\newsiamremark{rem}{Remark}
\newtheorem{conj}{Conjecture}[section]
\crefname{Def}{Definition}{Definitions}
\crefname{thm}{Theorem}{Theorems}
\crefname{lem}{Lemma}{Lemmas}
\crefname{cor}{Corollary}{Corollaries}
\crefname{prop}{Proposition}{Propositions}
\crefname{rem}{Remark}{Remarks}
\crefname{conj}{Conjecture}{Conjectures}
\AddToHook{env/lem/begin}{\crefalias{theorem}{lem}}
\AddToHook{env/cor/begin}{\crefalias{theorem}{cor}}
\AddToHook{env/prop/begin}{\crefalias{theorem}{prop}}
\AddToHook{env/Def/begin}{\crefalias{theorem}{Def}}
\AddToHook{env/rem/begin}{\crefalias{theorem}{rem}}

\newcommand{\setsep}{\,|\,}
\newcommand{\dd}{\,\mathrm{d}}
\newcommand{\sci}[2]{#1\mathrm{E}{#2}}
\DeclareMathOperator{\dist}{dist}
\DeclareMathOperator{\diam}{diam}
\DeclareMathOperator{\interior}{int}

\headers{Well-separated nested spherical designs}{Y. Xiao and X. Zhuang}

\title{Uniformly well-separated nested spherical designs}

\author{Yuchen Xiao\thanks{Department of Mathematics, City University of
Hong Kong, Tat Chee Avenue, Kowloon Tong, Hong Kong
(\email{yc.xiao@my.cityu.edu.hk}, \email{xzhuang7@cityu.edu.hk}).}
\and Xiaosheng Zhuang\footnotemark[1]}

\ifpdf
\hypersetup{
  pdftitle={Uniformly well-separated nested spherical designs},
  pdfauthor={Yuchen Xiao and Xiaosheng Zhuang}
}
\fi

\begin{document}
\maketitle

\begin{abstract}
We prove that nested spherical designs can be chosen uniformly
well-separated. For each $d\ge2$, every strictly increasing sequence of
degrees admits a strictly nested sequence of spherical designs
whose separation is at least $\rho_d N^{-1/d}$, where $N$ is the number of
points and $\rho_d>0$ depends only on $d$. The main step is an extension
theorem for a given finite set $X\subset\mathbb S^d$. Let $\delta_X$ be its
minimum Euclidean distance between distinct points, with $\delta_X=+\infty$
when $X$ has at most one point.
For every integer $t'\ge1$ and every integer
$K\ge A_d\max\{(t')^d,\delta_X^{-d}\}$, there is a spherical $t'$-design
$X'\supsetneq X$ with exactly $K$ points and separation at least
$\rho_dK^{-1/d}$, where $A_d>0$ depends only on $d$.
Taking $X=\emptyset$ gives a standard design, and taking $X$
to be a $t$-design with $t\le t'$ gives a nested pair. We prove the theorem
by replacing points in the Bondarenko-Radchenko-Viazovska construction
and bounding the difference between each inserted and removed evaluation by a
Marcinkiewicz-Zygmund inequality. The resulting chains have optimal-order
point counts when the degrees grow sufficiently rapidly. Subtracting the
two design identities gives necessary growth conditions for strict nested chains.
We compute well-separated numerical nested designs on $\mathbb S^2$ by
minimizing the spherical functional $A_{N,t}$ with a
separation penalty, using a trust-region method. The experiments use nine
families of initial point sets. With $N=(t+1)^2$, the spiral chain reaches
$t=400$. We also certify 17 nearby exact nested chains by a computer-assisted
proof using joint interval contraction tests.
\end{abstract}



\section{Introduction}\label{sec:intro}

Let $\mathbb{S}^d:=\{\bm x\in\mathbb{R}^{d+1}\setsep\lVert\bm x\rVert=1\}$ be the
unit sphere of $\mathbb{R}^{d+1}$, where $\lVert\cdot\rVert$ is the Euclidean
norm, and let $\mu_d$ be the surface measure on $\mathbb{S}^d$ normalized by
$\mu_d(\mathbb{S}^d)=1$.  Denote by $\Pi_t:=\Pi_t(\mathbb{S}^d)$ the space of
$(d+1)$-variate polynomials of total degree at most $t$ restricted to
$\mathbb{S}^d$.  A point set $X:=\{\bm x_1,\ldots,\bm x_N\}\subset\mathbb{S}^d$
of $N\ge1$ distinct points is called a \emph{spherical $t$-design} if
\begin{equation}\label{eq:design}
\frac{1}{N}\sum_{i=1}^Np(\bm x_i)=\int_{\mathbb{S}^d}p(\bm x)\dd\mu_d(\bm x)
\qquad\forall p\in\Pi_t.
\end{equation}
A spherical $t$-design provides an equal-weight quadrature rule
on $\mathbb S^d$ that is exact for every polynomial in $\Pi_t$.
Spherical designs were introduced by Delsarte, Goethals, and Seidel (DGS)
\cite{delsarte1977}, who showed that a spherical
$t$-design on $\mathbb{S}^d$ has at least a constant multiple of $t^d$ points,
with a constant depending only on $d$. More precisely, for $d\ge1$ and integer $m$,
\begin{equation}\label{eq:dgs}
 N\ge
 \begin{cases}
 \displaystyle\binom{m+d}{d}+\binom{m+d-1}{d},
 &t=2m,\quad m\ge1,\\[6pt]
 \displaystyle 2\binom{m+d}{d},
 &t=2m+1,\quad m\ge0.
 \end{cases}
\end{equation}
The
\emph{separation distance} of a finite point set $X\subset\mathbb{S}^d$ is
\begin{equation}\label{eq:sep}
\delta_X:=\min\{\lVert\bm x-\bm y\rVert\setsep\bm x,\bm y\in X,\ \bm x\neq\bm y\},
\end{equation}
with the convention $\delta_X:=+\infty$ if $\lvert X\rvert\le1$, where
$\lvert X\rvert$ denotes the number of points of $X$.  If $\lvert X\rvert\ge2$,
then the spherical caps
$\{\bm y\in\mathbb{S}^d\setsep\lVert\bm y-\bm x\rVert<\delta_X/2\}$, $\bm x\in X$,
are pairwise disjoint, and hence $\delta_X\le L_d\lvert X\rvert^{-1/d}$ with a
constant $L_d$ depending only on $d$.  A family of point sets on $\mathbb{S}^d$ is called
\emph{well-separated} if there is a constant $\gamma>0$ such that
$\delta_X\ge\gamma\lvert X\rvert^{-1/d}$ for all point sets $X$ of the family.
For a nested chain, uniform well-separation means that the same
constant $\gamma$ applies at every level.

For fixed $d$ and $t$, Seymour and Zaslavsky \cite{seymour1984}
proved the existence of spherical $t$-designs for every sufficiently
large number of points. Korevaar and Meyers \cite{korevaar1993}
conjectured that spherical $t$-designs can be chosen with $O(t^d)$ points.

Using the Brouwer degree, Bondarenko, Radchenko, and Viazovska (BRV)
\cite{brv2013} proved this conjecture: for each $d$ there is a constant $C_d$
such that a
spherical $t$-design on $\mathbb{S}^d$ with $N$ points exists for every
$N\ge C_dt^d$.  In \cite{brv2015}, they showed that these designs can be
chosen well-separated: for each $d\ge2$ there are constants $C_d,\rho_d>0$
such that for every $t\in\mathbb{N}$ and every $N>C_dt^d$ there exists a
spherical $t$-design $X\subset\mathbb{S}^d$ with
$\delta_{X}\ge\rho_dN^{-1/d}$. We use the constants $C_d$ and $\rho_d$
specified in \cref{lem:brv} below, which are obtained from their proof.
Spherical designs are used in numerical integration and interpolation
\cite{an2010,daixu2013,womersley2018}, function approximation \cite{xiao2025},
noisy data fitting, sparse signal recovery, and denoising
\cite{chenwomersley2018,lin2024,xiao2023}.
Brauchart, Saff, Sloan, and Womersley \cite{brauchart2014} study their role
in optimal-order quasi-Monte Carlo (QMC) integration on the sphere.
Related quadrature and approximation constructions are developed by
Le Gia and Mhaskar \cite{legia2008}.
For further background on point distributions, discrepancy, and energy
on the sphere, see
\cite{bilykdai2019,brauchartgrabner2015,grabnerstepanyuk2019,saffkuijlaars1997}.

Nested point sets, in which each refinement contains all previously used
points, allow function values to be reused in multilevel computations, for
instance in spherical framelet systems based on spherical designs of increasing
degrees \cite{xiao2023}.  Zheng and Zhuang
\cite[Theorem~2 and Corollary~1]{zheng2024} proved that for every finite point set $X\subset\mathbb{S}^d$
and every $t'\in\mathbb{N}$, the union of $X$ with a suitable set of
sufficiently many points is a spherical $t'$-design, and they deduced the
existence of nested spherical designs.  Their proof applies the construction in
the proof of \cite[Theorem~1]{brv2013} with modified constants
\cite[Appendix~B]{zheng2024}, together with a lower bound for the point
evaluations at the points of $X$ on the boundary of the domain used in the
degree argument.  In \cite[p.~1, footnote~1]{zheng2024}, point sets and spherical designs are
allowed to be multisets, so the added points may coincide with each other or
with points of $X$, and no separation property is established.

In this paper, we show that nesting and uniform separation are compatible.
We use $X$ and $X'$ for a nested pair of degrees $t$ and $t'$, respectively,
and $X_j$ for level $j$ of a chain with degree $t_j$. Optimal order means
that the number of points is bounded above and below by positive multiples
of the degree to the power $d$, with constants independent of the degree.

\begin{thm}\label{thm:main}
For each $d\ge2$, there is a constant $\rho_d>0$ such that, for every
sequence of positive integers $t_0<t_1<\cdots$, there are finite point sets
$X_0\subsetneq X_1\subsetneq\cdots\subset\mathbb S^d$ such that, for every
$j\ge0$, the set $X_j$ is a spherical $t_j$-design and
\begin{equation}\label{eq:main-sep}
\delta_{X_j}\ge\rho_d\lvert X_j\rvert^{-1/d}.
\end{equation}
\end{thm}

The proof is based on \cref{thm:extension}, which extends any prescribed
finite set of distinct points $X$ to a spherical $t'$-design $X'$ with
exactly $K$ points whenever
$K\ge A_d\max\{(t')^d,\delta_X^{-d}\}$, where $A_d$ is chosen in
\eqref{eq:extension-constant}, and the separation constant is the same
$\rho_d$ as in \cref{lem:brv}. The prescribed set need not itself be a
design. The empty set gives a standard well-separated design, while a
$t$-design with $t\le t'$ gives a nested pair $X\subsetneq X'$.

We assign each point of $X$ to a different cell of a sufficiently fine
BRV partition. We omit that cell's moving point and insert the prescribed
point. Every remaining moving point stays uniformly inside its cell, so
it is separated from $X$ and from the other new points. To keep the boundary inner product positive in the Brouwer degree
argument, we bound the difference between each inserted evaluation and
the evaluation it replaces. Both points
lie in the same small cell. A separate Marcinkiewicz-Zygmund (MZ) sampling
estimate then controls
the sum of their differences.

Iterating the extension theorem proves \cref{thm:main}. It also gives
optimal-order point counts when the degrees grow by a sufficiently large factor,
and well-separated pairs for every pair of degrees, with a common
optimal-order upper bound on their point counts. The shell identity
gives a complementary restriction: $X'\setminus X$ is itself a design of
the lower degree. Consequently, strict chains through all consecutive
degrees cannot have optimal-order point counts. We also show that the exact
common-coefficient conjecture of Zheng and Zhuang
\cite[p.~8, Section~5]{zheng2024} cannot hold (\cref{thm:obstruction}).
These results leave open the existence of an
infinite optimal-order separated chain for a prescribed doubling schedule.

The paper is organized as follows. We present the preliminaries in
\cref{sec:pre}. In \cref{sec:shells}, we establish the shell identity and
the resulting lower bounds. In \cref{sec:construction}, we prove the
extension theorem and derive its consequences for nested chains and pairs
of designs. In \cref{sec:numerics}, we present the numerical construction,
experiments, and computer-assisted certificates. Finally, we give our
conclusions and discuss open questions in \cref{sec:conclusion}.

\Needspace{6\baselineskip}
\section{Preliminaries}\label{sec:pre}

\subsection{Distances and partitions}

For $\bm x,\bm y\in\mathbb{S}^d$, let
$\dist(\bm x,\bm y):=\arccos(\bm x\cdot\bm y)\in[0,\pi]$ be the geodesic
distance. Since the chordal distance satisfies
$\lVert\bm x-\bm y\rVert=2\sin(\dist(\bm x,\bm y)/2)$, we have
\begin{equation}\label{eq:chord-geodesic}
\frac{2}{\pi}\dist(\bm x,\bm y)\le\lVert\bm x-\bm y\rVert\le\dist(\bm x,\bm y),
\qquad\bm x,\bm y\in\mathbb{S}^d.
\end{equation}
For $\bm x\in\mathbb{S}^d$ and a nonempty set $A\subset\mathbb{S}^d$, let
$\delta(\bm x,A):=\inf_{\bm y\in A}\lVert\bm x-\bm y\rVert$ and
$\dist(\bm x,A):=\inf_{\bm y\in A}\dist(\bm x,\bm y)$, and let
$\diam A:=\sup_{\bm x,\bm y\in A}\dist(\bm x,\bm y)$.  Interiors
$\interior A$, closures $\overline{A}$, and boundaries $\partial A$ are taken
with respect to the topology of $\mathbb{S}^d$.

Following \cite{brv2015}, a finite collection
$\mathcal R=\{R_1,\ldots,R_K\}$ of closed sets $R_i\subset\mathbb{S}^d$ is
called an \emph{area-regular partition} of $\mathbb{S}^d$ if
$\bigcup_{i=1}^KR_i=\mathbb{S}^d$, $\mu_d(R_i)=1/K$ for $i=1,\ldots,K$, and
$\mu_d(R_i\cap R_k)=0$ for $i\neq k$.  Its \emph{partition norm} is
$\lVert\mathcal R\rVert:=\max_{1\le i\le K}\diam R_i$, and $\mathcal R$ is
called \emph{convex} if every $R_i$ is geodesically convex.

We record three elementary properties of area-regular partitions.
The order bound in part~\textup{(iii)} is also noted in
\cite[Section~3]{brv2015}. The proof below gives an explicit constant.

\begin{lem}\label{lem:partition}
Let $\mathcal R=\{R_1,\ldots,R_K\}$ be an area-regular partition of
$\mathbb{S}^d$.
\begin{enumerate}[label=\textup{(\roman*)}]
\item $\interior R_i\cap\interior R_k=\emptyset$ for $i\neq k$.
\item For every finite set $X\subset\mathbb{S}^d$,
\begin{equation*}
\bigl\lvert\{i\in\{1,\ldots,K\}\setsep\interior R_i\cap X\neq\emptyset\}\bigr\rvert
\le\lvert X\rvert.
\end{equation*}
\item $\lVert\mathcal R\rVert\ge c_dK^{-1/d}$, where
$c_d:=(d\,\omega_d/\omega_{d-1})^{1/d}$ and $\omega_k$ denotes the surface
area of $\mathbb{S}^k$.
\end{enumerate}
\end{lem}

\begin{proof}
(i) The set $\interior R_i\cap\interior R_k$ is open in $\mathbb{S}^d$ and
contained in $R_i\cap R_k$, which has measure zero.  Since every nonempty open
subset of $\mathbb{S}^d$ has positive measure, this set is empty.

(ii) For every index $i$ in the set on the left-hand side, choose a point
$\bm x_i\in\interior R_i\cap X$.  By (i), $\bm x_i\neq\bm x_k$ for $i\neq k$.
Hence $i\mapsto\bm x_i$ is an injective map into $X$.

(iii) Let $D:=\diam R_1$ and fix $\bm x\in R_1$.  Then $R_1$ is contained in
the cap $\{\bm y\in\mathbb{S}^d\setsep\dist(\bm x,\bm y)\le D\}$, whose measure
is
\begin{equation*}
\frac{\omega_{d-1}}{\omega_d}\int_0^{D}\sin^{d-1}\theta\dd\theta
\le\frac{\omega_{d-1}}{d\,\omega_d}D^d.
\end{equation*}
Therefore $1/K=\mu_d(R_1)\le\omega_{d-1}D^d/(d\,\omega_d)$, that is,
$\lVert\mathcal R\rVert\ge D\ge c_dK^{-1/d}$.
\end{proof}

We also record an elementary boundary-distance estimate, with a proof
for completeness.

\begin{lem}\label{lem:exit}
Let $R\subset\mathbb{S}^d$ be closed, let $\bm x\in\interior R$, and let
$\bm y\in\mathbb{S}^d\setminus\interior R$.  Then $\partial R\neq\emptyset$ and
$\lVert\bm x-\bm y\rVert\ge\delta(\bm x,\partial R)$.
\end{lem}

\begin{proof}
Let
$B:=\{\bm z\in\mathbb{S}^d\setsep\lVert\bm x-\bm z\rVert\le\lVert\bm x-\bm y\rVert\}$.
The set $B$ is connected.  Indeed, if $-\bm x\in B$, then
$\lVert\bm x-\bm y\rVert=2$ and $B=\mathbb{S}^d$.  Otherwise, for every
$\bm z\in B$, the shorter great circle arc from $\bm x$ to $\bm z$ is contained
in $B$, because the Euclidean distance from $\bm x$ increases along this arc.

The sets $\interior R$ and $\mathbb{S}^d\setminus\overline{\interior R}$ are
open and disjoint, and $\bm x\in B\cap\interior R$.  Suppose that $B$ does not
meet $\partial(\interior R)=\overline{\interior R}\setminus\interior R$.  Since
$\bm y\notin\interior R$, we then have
$\bm y\in B\setminus\overline{\interior R}$, and the two open sets above
separate $B$, which is impossible.  Hence there is a point
$\bm z\in B\cap\partial(\interior R)$.  As $R$ is closed,
$\overline{\interior R}\setminus\interior R\subset R\setminus\interior R=\partial R$.
Consequently, $\bm z\in\partial R$ and
$\delta(\bm x,\partial R)\le\lVert\bm x-\bm z\rVert\le\lVert\bm x-\bm y\rVert$.
\end{proof}

\subsection{Polynomials and the Brouwer degree}\label{sec:polynomials}

Let $\Pi_t^0:=\{p\in\Pi_t\setsep\int_{\mathbb{S}^d}p\dd\mu_d=0\}$ with the inner
product $\langle p,q\rangle:=\int_{\mathbb{S}^d}pq\dd\mu_d$, and write
$\lVert\cdot\rVert_{L^s}$ for the norms of $L^s(\mathbb{S}^d,\mu_d)$.  For
$\bm x\in\mathbb{S}^d$, the Riesz representative $G_{\bm x}\in\Pi_t^0$
of point evaluation is defined by
\begin{equation}\label{eq:riesz}
\langle G_{\bm x},p\rangle=p(\bm x),\qquad p\in\Pi_t^0.
\end{equation}
If
$\phi_1,\ldots,\phi_n$ is an orthonormal basis of $\Pi_t^0$, then
$G_{\bm x}=\sum_{k=1}^n\phi_k(\bm x)\phi_k$.  Hence
$\bm x\mapsto G_{\bm x}$ is continuous, and the Cauchy-Schwarz inequality gives
\begin{equation}\label{eq:kernel}
\lvert p(\bm x)\rvert\le\Bigl(\sum_{k=1}^n\phi_k(\bm x)^2\Bigr)^{1/2}\lVert p\rVert_{L^2}
=\bigl(\dim\Pi_t^0\bigr)^{1/2}\lVert p\rVert_{L^2},
\qquad p\in\Pi_t^0,\ \bm x\in\mathbb{S}^d,
\end{equation}
where we used that, by the addition theorem for spherical harmonics,
$\sum_{k=1}^n\phi_k(\bm x)^2$ is independent of $\bm x$ and therefore equal to
its integral $n$.  In the same way,
$\lVert f\rVert_{L^\infty}\le(\dim\Pi_s)^{1/2}\lVert f\rVert_{L^2}$ for all
$f\in\Pi_s$ and $s\ge0$.  Since \eqref{eq:design} holds for constant
polynomials, a nonempty finite point set $X\subset\mathbb{S}^d$ is a spherical
$t$-design if
and only if $\sum_{\bm x\in X}p(\bm x)=0$ for all $p\in\Pi_t^0$, that is,
\begin{equation}\label{eq:moment}
\sum_{\bm x\in X}G_{\bm x}=0.
\end{equation}

For $p\in\Pi_t$ and $\bm x\in\mathbb{S}^d$, let $\nabla p(\bm x)$ denote the
spherical gradient, that is, the gradient of
$\bm z\mapsto p(\bm z/\lVert\bm z\rVert)$ at $\bm z=\bm x$.  If $p$ is the
restriction of a polynomial $P$ of degree at most $t$ on $\mathbb{R}^{d+1}$,
then
\begin{equation}\label{eq:gradient}
\nabla p(\bm x)=\nabla P(\bm x)-\bigl(\bm x\cdot\nabla P(\bm x)\bigr)\bm x,
\qquad\bm x\in\mathbb{S}^d,
\end{equation}
so every component of $\nabla p$ belongs to $\Pi_{t+1}$.  The functional
$p\mapsto\int_{\mathbb{S}^d}\lvert\nabla p\rvert\dd\mu_d$ is a norm on
$\Pi_t^0$.  As in \cite{brv2013,brv2015}, let
\begin{equation}\label{eq:omega}
\Omega_t:=\Bigl\{p\in\Pi_t^0\setsep
\int_{\mathbb{S}^d}\lvert\nabla p(\bm x)\rvert\dd\mu_d(\bm x)<1\Bigr\}.
\end{equation}
Then $\Omega_t$ is a bounded open neighborhood of $0$ in $\Pi_t^0$, and
$\int_{\mathbb{S}^d}\lvert\nabla p\rvert\dd\mu_d=1$ for every
$p\in\partial\Omega_t$.  We use the following consequence of Brouwer degree
theory \cite[Theorems~1.2.6 and~1.2.9]{oregan2006}, applied to $\Pi_t^0$ by
means of an orthonormal basis. See also \cite[Theorem~B]{brv2015}.

\begin{thm}[\cite{oregan2006}]\label{thm:degree}
Let $V$ be a finite-dimensional real inner product space, let $\Omega\subset V$
be a bounded open set with $0\in\Omega$, and let $f:V\to V$ be continuous.  If
$\langle v,f(v)\rangle>0$ for all $v\in\partial\Omega$, then $f(v)=0$ for some
$v\in\Omega$.
\end{thm}

\subsection{Results used from the BRV construction}\label{sec:brv-inputs}

We collect the results from \cite{brv2015} used in \cref{sec:brv}.
The notation changes are listed below.
\begin{center}
\begin{tabular}{@{}lll@{}}
\toprule
BRV notation & Our notation & Meaning\\
\midrule
$\mathcal P_t$ & $\Pi_t^0$ & Mean-zero polynomials\\
$N$ & $K$ (or $L$) & Number of partition cells\\
$K_d$ & $\kappa_d$ & Partition diameter constant\\
$B_d$ & $m_d$ & MZ degree threshold\\
$\delta$ & $\vartheta$ & Fraction of inward contraction\\
$\bm x_i(p)$ & $\bm\xi_i(p)$ & Moving point in cell $i$\\
\bottomrule
\end{tabular}
\end{center}
In particular, $m_d$ is unrelated to the sampling constant $B_d$ defined
later in \eqref{eq:sampling-constants}.

\begin{prop}[BRV partitions, {\cite[Proposition~1 and Remark~1]{brv2015}}]\label{prop:brv-partition}
For each $d\ge2$, there are constants $\kappa_d,b_d>0$ such that, for every
positive integer $K$, there is a convex area-regular partition
$\mathcal R=\{R_1,\ldots,R_K\}$ with
\begin{equation}\label{eq:brv-partition-input}
 \lVert\mathcal R\rVert\le\kappa_dK^{-1/d},\qquad
 \{\bm z\in\mathbb S^d:\dist(\bm x_i,\bm z)\le b_dK^{-1/d}\}
 \subset R_i
\end{equation}
for suitable centers $\bm x_i\in\interior R_i$, $i=1,\ldots,K$.
\end{prop}
The constant $\kappa_d$ controls the cell diameter and $b_d$ the radius of an
inscribed cap.

For these partitions with $\lVert\mathcal R\rVert\le\pi/4$, there is a
constant $\beta_d\in(0,1)$, depending only on $d$, that bounds the integral
of the distance to the cell boundary from below:
\begin{equation}\label{eq:brv-depth}
 \int_{R_i}\dist(\bm x,\partial R_i)\dd\mu_d(\bm x)
 \ge\frac{\beta_d}{K}\lVert\mathcal R\rVert,
 \qquad i=1,\ldots,K.
\end{equation}
This is the estimate in \cite[(29)]{brv2015}. To see it directly, put
$r=b_dK^{-1/d}$. The concentric cap of radius $r/2$ has measure at least
a positive constant depending only on $d$ times $r^d$, and every point
in it is at distance at least $r/2$ from $\partial R_i$. Integration over
this cap and $\lVert\mathcal R\rVert\le\kappa_dK^{-1/d}$ give
\eqref{eq:brv-depth}, after decreasing $\beta_d$ if necessary.

\begin{thm}[MZ inequality, {\cite[Theorem~C]{brv2015}}]\label{thm:brv-mz}
For each $d\ge2$, there are constants $r_d>0$ and an integer $m_d\ge1$
with the following property. Let $m>m_d$ be an integer and $0<\eta<1$.
If a convex area-regular partition $\mathcal R=\{R_1,\ldots,R_K\}$ satisfies
$\lVert\mathcal R\rVert<\eta r_d/m$, then, for every choice of
$\bm u_i\in R_i$ and every $q\in\Pi_m$,
\begin{equation}\label{eq:brv-mz-full}
 (1-\eta)\int_{\mathbb S^d}|q|\dd\mu_d
 \le\frac1K\sum_{i=1}^K|q(\bm u_i)|
 \le(1+\eta)\int_{\mathbb S^d}|q|\dd\mu_d.
\end{equation}
The representatives may lie on cell boundaries, by continuity from interior
representatives.
\end{thm}

This is the $L^1$ case of \cite[Theorem~3.1, (3.28)]{mhaskar2001},
after normalizing surface measure and using equal-area cells.
The constant $r_d$ controls the permitted cell diameter and $m_d$ is the degree
threshold. We keep these constants from \cref{thm:brv-mz} fixed and choose
the relative error $\eta$ in each application.
For MZ inequalities and positive cubature on spherical caps, see
Dai and Wang \cite{dai2010}.

\begin{lem}[BRV gradient estimates, {\cite[Lemma~2]{brv2015}}]\label{lem:brv-gradient}
Let $m\ge m_d$ be an integer and $0<\eta<1$. Suppose that a convex
area-regular partition $\mathcal R=\{R_1,\ldots,R_K\}$ satisfies
$\lVert\mathcal R\rVert<\eta r_d/(m+1)$. For $p\in\Pi_m$ and any choices
$\bm u_i,\bm v_i\in R_i$,
\begin{equation}\label{eq:brv-gradient-oscillation}
 \frac1K\sum_{i=1}^K
 |\nabla p(\bm u_i)-\nabla p(\bm v_i)|
 \le8d\eta\int_{\mathbb S^d}|\nabla p|\dd\mu_d,
\end{equation}
and
\begin{equation}\label{eq:brv-gradient-average}
 (1-8d\eta)\int_{\mathbb S^d}|\nabla p|\dd\mu_d
 \le\frac1K\sum_{i=1}^K|\nabla p(\bm u_i)|
 \le(1+8d\eta)\int_{\mathbb S^d}|\nabla p|\dd\mu_d.
\end{equation}
\end{lem}
\begin{proof}
For $q\in\Pi_{m+1}$, let $a_i$ and $b_i$ be the maximum and minimum of
$|q|$ on $R_i$. Continuity and connectedness give
$|q(\bm u_i)-q(\bm v_i)|\le2(a_i-b_i)$: if $q$ changes sign, then
$b_i=0$. Otherwise the factor $2$ is unnecessary.
Since $m+1>m_d$, applying \cref{thm:brv-mz} at degree $m+1$ to the maximizing and minimizing
representatives yields
\begin{equation*}
 \frac1K\sum_i|q(\bm u_i)-q(\bm v_i)|
 \le4\eta\int_{\mathbb S^d}|q|\dd\mu_d.
\end{equation*}
Apply this to the $d+1$ components of $\nabla p$, which belong to
$\Pi_{m+1}$ by \eqref{eq:gradient}. The Cauchy-Schwarz inequality and
$4\sqrt{d+1}\le8d$ prove \eqref{eq:brv-gradient-oscillation}.
Finally, choose $\bm v_i\in R_i$ so that
$|\nabla p(\bm v_i)|=K\int_{R_i}|\nabla p|\dd\mu_d$. Such a point
exists by continuity and connectedness. The triangle inequality gives
\eqref{eq:brv-gradient-average}. These non-strict inequalities include
constant polynomials.
\end{proof}

\begin{lem}[BRV maximizer, {\cite[Lemma~3]{brv2015}}]\label{lem:brv-maximizer}
Let $R\subset\mathbb S^d$ be closed and geodesically convex with
$\diam R<\pi/2$, and let $\bm x\in\interior R$. For each nonzero
$\bm v\in\mathbb R^{d+1}$ with $\bm x\cdot\bm v=0$, there is a unique
$\bm z\in R$ such that
\begin{equation*}
 \bm z\cdot\bm v=\max_{\bm w\in R}\bm w\cdot\bm v.
\end{equation*}
The maximizer depends continuously on $\bm v\ne0$. Along the shortest
geodesic from $\bm z$ to any $\bm w\in R$, the scalar product with
$\bm v$ is nonincreasing.
\end{lem}

\section{Added points and lower bounds}\label{sec:shells}
The results of this section hold for $d\ge1$. They also hold for multisets:
a repeated point is counted each time it occurs in the point count and
in sums. Inclusion and set difference also count repetitions. The separated
extension theorem in \cref{sec:extension} concerns distinct points.

\begin{prop}[The added points form a design]\label{prop:shell}
Let $X\subsetneq X'$ be finite sets, or a proper submultiset and multiset.
Suppose that $X$ is a spherical $t$-design and $X'$ is a spherical
$t'$-design, where $1\le t\le t'$. Then the nonempty set of added points,
$W:=X'\setminus X$, is a spherical $t$-design. We call $W$ the shell.
\end{prop}
\begin{proof}
For $p\in\Pi_t$, the two design identities \eqref{eq:design} give
\begin{equation*}
 \sum_{\bm w\in W}p(\bm w)
 =\sum_{\bm x\in X'}p(\bm x)-\sum_{\bm x\in X}p(\bm x)
 =(\lvert X'\rvert-\lvert X\rvert)\int_{\mathbb S^d}p\dd\mu_d
 =\lvert W\rvert\int_{\mathbb S^d}p\dd\mu_d.
\end{equation*}
Division by $\lvert W\rvert>0$ proves the assertion.
\end{proof}

\begin{lem}[A lower bound on the number of points]\label{lem:rank}
Every nonempty spherical $t$-design $W$, with integer $t\ge1$,
satisfies
\begin{equation}\label{eq:weak-dgs}
 \lvert W\rvert\ge\binom{\lfloor t/2\rfloor+d}{d}
 \ge c_d^{\mathrm{sh}}t^d,\qquad
 c_d^{\mathrm{sh}}:=\frac1{2^d d!}.
\end{equation}
\end{lem}
\begin{proof}
Put $m=\lfloor t/2\rfloor$. If $q\in\Pi_m$ vanishes at every point of
$W$, exactness for $q^2\in\Pi_{2m}\subset\Pi_t$ gives
$\int_{\mathbb S^d}q^2\dd\mu_d=0$. Hence $q=0$. Evaluation on $W$
therefore defines an injective linear map from $\Pi_m$ into
$\mathbb R^{\lvert W\rvert}$, even when $W$ contains repeated points.
Polynomials on $\mathbb R^{d+1}$ of total degree at most $m$ that depend
only on $x_1,\ldots,x_d$ restrict to a subspace of $\Pi_m$ of dimension
$\binom{m+d}{d}$: restriction is injective because the projection of
$\mathbb S^d$ onto these coordinates contains the open unit ball. Thus
\begin{equation*}
 \lvert W\rvert\ge\dim\Pi_m\ge\binom{m+d}{d}
 =\frac{(m+1)\cdots(m+d)}{d!}
 \ge\frac{t^d}{2^d d!},
\end{equation*}
where the last inequality follows from $m+k\ge t/2$ for $k=1,\ldots,d$.
\end{proof}

The classical DGS bounds \eqref{eq:dgs} are stronger than
\eqref{eq:weak-dgs}. The elementary bound above gives the explicit constant
$c_d^{\mathrm{sh}}$ used in the following arguments and includes multisets.

\begin{cor}[Necessary growth along a strict chain]\label{cor:chain}
Let $X_0\subsetneq X_1\subsetneq\cdots$ be spherical $t_j$-designs, where
$1\le t_0<t_1<\cdots$, and put $N_j:=\lvert X_j\rvert$. With
$c_d^{\mathrm{sh}}$ defined in \eqref{eq:weak-dgs},
\begin{equation}\label{eq:chain-lower}
 N_j\ge N_0+c_d^{\mathrm{sh}}\sum_{k=0}^{j-1}t_k^d.
\end{equation}
Consequently, $N_j=O(t_j^d)$ requires
$\sup_j t_j^{-d}\sum_{k<j}t_k^d<\infty$.
For $t_j=t_0+j$, one necessarily has $N_j=\Omega(t_j^{d+1})$.
\end{cor}
\begin{proof}
Apply \cref{prop:shell,lem:rank} to every successive difference and add
the resulting inequalities. For consecutive degrees $t_j=t_0+j$, since
$t_0\ge1$,
\begin{equation*}
 \sum_{k=0}^{j-1}(t_0+k)^d\ge\sum_{k=1}^{j}k^d
 \ge\int_0^j u^d\,du=\frac{j^{d+1}}{d+1}.
\end{equation*}
If $j\ge t_0$, then $t_j\le2j$, so \eqref{eq:chain-lower} gives
\begin{equation*}
 N_j\ge\frac{j^{d+1}}{2^d(d+1)d!}
 \ge\frac{t_j^{d+1}}{2^{2d+1}(d+1)d!}.
\end{equation*}
No separation hypothesis is needed.
\end{proof}

Zheng and Zhuang \cite[p.~4, Section~2]{zheng2024} define being of
order $h(t,t',d)$ by the equality $N=Ch(t,t',d)$, where $C$ depends
only on $d$. With this convention, their conjecture takes the following form.

\begin{conj}[Zheng and Zhuang {\cite[p.~8, Section~5]{zheng2024}}]\label{conj:zheng-zhuang}
For each fixed $d\ge1$, there is a constant $C=C(d)>0$ such that every
pair of positive integers $t<t'$ admits nested spherical
designs $X\subset X'$ on $\mathbb S^d$, of degrees $t$ and $t'$, with
\begin{equation}\label{eq:common}
 \lvert X\rvert=Ct^d,\qquad \lvert X'\rvert=C(t')^d.
\end{equation}
The pair may depend on $(t,t')$, but $C$ must be the same for all pairs.
\end{conj}

The following theorem disproves \cref{conj:zheng-zhuang}.

\begin{thm}[No common exact coefficient]\label{thm:obstruction}
For every $d\ge1$, no constant $C>0$ has the property stated in
\cref{conj:zheng-zhuang}.
The same conclusion holds if both point counts in \eqref{eq:common}
are replaced by their ceilings or their floors.
\end{thm}
\begin{proof}
Suppose that such a constant exists and take $t'=t+1$. The number of points
increases, so the inclusion is proper. By \cref{prop:shell}
and the bound \eqref{eq:weak-dgs},
\begin{align*}
 c_d^{\mathrm{sh}}t^d
 &\le \lvert X'\rvert-\lvert X\rvert
 =C\bigl((t+1)^d-t^d\bigr)\\
 &=C\sum_{k=0}^{d-1}(t+1)^{d-1-k}t^k
 \le Cd(t+1)^{d-1}\le Cd2^{d-1}t^{d-1},
\end{align*}
which gives a contradiction when $t>Cd2^{d-1}/c_d^{\mathrm{sh}}$.
For ceilings or floors, put $n_t=\lceil Ct^d\rceil$ or
$n_t=\lfloor Ct^d\rfloor$. This nondecreasing, unbounded integer sequence
has $n_{t+1}>n_t$ for arbitrarily large $t$. At these indices,
\begin{equation*}
 c_d^{\mathrm{sh}}t^d\le n_{t+1}-n_t
 \le Cd2^{d-1}t^{d-1}+1,
\end{equation*}
which gives a contradiction for sufficiently large $t$.
\end{proof}

The proof uses only one pair of adjacent degrees and also applies to
multisets. The exact equalities in \eqref{eq:common} are essential.
Upper bounds $\lvert X\rvert\le Ct^d$ and
$\lvert X'\rvert\le C(t')^d$, with a common constant $C=C(d)>0$, do not imply
$\lvert X'\rvert-\lvert X\rvert\le C\bigl((t')^d-t^d\bigr)$.
For $d\ge2$, \cref{cor:pairwise} gives well-separated pairs satisfying
these two upper bounds.

\begin{rem}[Adjacent degrees and limitations]
Strictly nested pairs of degrees $t$ and
$t'=t+1$ also cannot satisfy $\lvert X\rvert=Ct^d+o(t^d)$ and
$\lvert X'\rvert=C(t+1)^d+o(t^d)$ as $t\to\infty$.
Strictness is needed here because the two counts could otherwise agree.
In particular, $(t+1)^2$ points cannot be prescribed at every consecutive
degree on $\mathbb S^2$. Degrees $6$ and $7$, for example, would have
$49$ and $64$ points. Their shell would have $15$ points and degree $6$,
contrary to the DGS bound \eqref{eq:dgs}, which requires at least $16$ points.
These arguments neither exclude
degree doubling nor prove that the necessary growth condition in
\cref{cor:chain} is sufficient.
\end{rem}

\section{Well-separated extensions and nested chains}\label{sec:construction}

Throughout this section, $d\ge2$. We first derive the moving-point bounds
in \cref{lem:brv} from the inputs
in \cref{sec:brv-inputs}. A separated sampling estimate then controls the
replacement of moving points by prescribed points in \cref{thm:extension}.
Iterating that theorem proves \cref{thm:main}.

\subsection{The BRV construction and separated sampling}\label{sec:brv}

The following lemma collects the properties of the construction in the proof
of \cite[Theorem~1]{brv2015} that are used in \cref{sec:extension}.  The lower
bound \eqref{eq:brv-margin} is not stated separately in \cite{brv2015}, but it
follows from the estimates in the proof there.

\begin{lem}\label{lem:brv}
Let $d\ge2$, and let $\kappa_d$ be the partition constant in
\cref{prop:brv-partition}. There are constants $C_d,a_d,\rho_d>0$ depending
only on $d$ with the following property.  For every positive integer $t$ and every integer
$K\ge C_dt^d$, there exist a convex area-regular partition
$\mathcal R=\{R_1,\ldots,R_K\}$ of $\mathbb{S}^d$ and continuous maps
$\bm\xi_i:\Pi_t^0\to\mathbb{S}^d$, $i=1,\ldots,K$, such that
$\bm\xi_i(p)\in R_i$ for all $i$ and all $p\in\Pi_t^0$,
where $\Pi_t^0$ and $\Omega_t$ are defined in \cref{sec:polynomials} and
\eqref{eq:omega}, respectively. Moreover,
\begin{equation}\label{eq:partition-diameter}
D_K:=\lVert\mathcal R\rVert=\max_i\diam R_i\le\kappa_dK^{-1/d},
\end{equation}
and
\begin{align}
\delta\bigl(\bm\xi_i(p),\partial R_i\bigr)&\ge\rho_dK^{-1/d},
&&p\in\Omega_t,\ i=1,\ldots,K,\label{eq:cell-margin}\\
\sum_{i=1}^Kp\bigl(\bm\xi_i(p)\bigr)&\ge a_dK^{1-1/d},
&&p\in\partial\Omega_t.\label{eq:brv-margin}
\end{align}
\end{lem}

\begin{proof}
Take $\kappa_d,b_d$ and the partition with centers $\bm x_i$ from
\cref{prop:brv-partition}. Its diameter bound \eqref{eq:brv-partition-input}
is exactly \eqref{eq:partition-diameter}. Take $\beta_d$ from \eqref{eq:brv-depth}.
With $r_d,m_d$ from \cref{thm:brv-mz}, set
\begin{equation*}
 \eta=\frac{\beta_d}{48d},\qquad
 \vartheta=\frac{\beta_d}{3},\qquad
 \varepsilon=\frac{\beta_d}{12}.
\end{equation*}
These are the sampling error, inward fraction and gradient cutoff,
respectively. Choose
\begin{equation*}
 C_d>\max\left\{8d^2,\left(\frac{4\kappa_d}{\pi}\right)^d,
 \left(\frac{\kappa_d(m_d+2)}{\eta r_d}\right)^d\right\}.
\end{equation*}
The condition $K>8d^2$ places us in the range treated explicitly in the
proof of \cite[Proposition~1]{brv2015}.
For $m:=\max\{t,m_d\}$, we have $m+1\le(m_d+2)t$. Thus
$K\ge C_dt^d$ ensures $D_K<\pi/4$ and
$D_K<\eta r_d/(m+1)$, as required by \cref{lem:brv-gradient}.

For $p\in\Pi_t^0$, let $\bm z_i\in R_i$ maximize
$\bm z\mapsto\bm z\cdot\nabla p(\bm x_i)$. This point is unique when
$\nabla p(\bm x_i)\ne0$ by \cref{lem:brv-maximizer}. Otherwise set
$\bm z_i=\bm x_i$. Let $\bm\gamma_i:[0,1]\to R_i$ be the constant-speed
shortest geodesic from $\bm x_i$ to $\bm z_i$, with the constant path
when the endpoints coincide. The point $\bm z_i$ and path $\bm\gamma_i$
depend on $p$. As in \cite[(22)--(23)]{brv2015}, define
\begin{equation}\label{eq:brv-moving-map}
 \bm\xi_i(p):=\bm\gamma_i\!\left(
 (1-\vartheta)\min\{\lvert\nabla p(\bm x_i)\rvert/\varepsilon,1\}
 \right).
\end{equation}
These maps stay in $R_i$ and are continuous where the gradient is nonzero
by \cref{lem:brv-maximizer}. At a zero gradient, continuity follows from
\begin{equation*}
 \dist(\bm x_i,\bm\xi_i(p))
 \le\lVert\mathcal R\rVert(1-\vartheta)
 \frac{\lvert\nabla p(\bm x_i)\rvert}{\varepsilon}.
\end{equation*}

We next prove \eqref{eq:brv-margin}.
For $p\in\partial\Omega_t$, put
$p_i^{\max}:=\max_{\bm z\in R_i}p(\bm z)$ and
$\bm y_i:=\bm\gamma_i(\min\{\lvert\nabla p(\bm x_i)\rvert/\varepsilon,1\})$.
The four estimates in the proof of \cite[Lemma~4, (30)--(33)]{brv2015}
are, in our notation,
\begin{subequations}\label{eq:brv-four-estimates}
\begin{align}
 \frac1K\sum_i p_i^{\max}
 &\ge D_K\beta_d(1-8d\eta),\label{eq:brv-gain}\\
 \frac1K\sum_i\bigl[p_i^{\max}-p(\bm z_i)\bigr]
 &\le8d\eta D_K,\label{eq:brv-linear-loss}\\
 \frac1K\left|\sum_i\bigl[p(\bm y_i)-p(\bm z_i)\bigr]\right|
 &\le D_K(\varepsilon+8d\eta),\label{eq:brv-cutoff-loss}\\
 \frac1K\left|\sum_i\bigl[p(\bm\xi_i(p))-p(\bm y_i)\bigr]\right|
 &\le D_K\vartheta(1+8d\eta).\label{eq:brv-inward-loss}
\end{align}
\end{subequations}
For \eqref{eq:brv-gain}, \cite[(28)]{brv2015} gives
\begin{equation*}
 p_i^{\max}-p(\bm x)
 \ge\min_{\bm z\in R_i}|\nabla p(\bm z)|\,
 \dist(\bm x,\partial R_i),\qquad \bm x\in R_i.
\end{equation*}
Integration, $\int p\dd\mu_d=0$, $\int|\nabla p|\dd\mu_d=1$,
and \eqref{eq:brv-depth}, \eqref{eq:brv-gradient-average} give the claimed
bound. Estimate \eqref{eq:brv-linear-loss} uses
\cref{lem:brv-maximizer} and \eqref{eq:brv-gradient-oscillation}.
Estimates \eqref{eq:brv-cutoff-loss} and \eqref{eq:brv-inward-loss} bound
the changes from the gradient cutoff and inward contraction in
\eqref{eq:brv-moving-map}, using the same gradient estimates.
Subtracting these three losses from the gain \eqref{eq:brv-gain} gives
\begin{equation*}
\begin{aligned}
\frac1K\sum_{i=1}^Kp\bigl(\bm\xi_i(p)\bigr)
&\ge\lVert\mathcal R\rVert\bigl(\beta_d(1-8d\eta)-16d\eta-\varepsilon
-\vartheta(1+8d\eta)\bigr)\\
&=\lVert\mathcal R\rVert\Bigl(\frac{\beta_d}{4}-\frac{2\beta_d^2}{9}\Bigr)
\ge\frac{\beta_d}{36}\lVert\mathcal R\rVert.
\end{aligned}
\end{equation*}
Together with \cref{lem:partition}(iii), this proves \eqref{eq:brv-margin}
with $a_d:=\beta_dc_d/36$.

Finally, we prove \eqref{eq:cell-margin} using the projection argument from
\cite[p.~111, proof of Lemma~4]{brv2015}. For $0<\alpha\le\pi/4$,
\begin{equation*}
1-\frac{\sin((1-\vartheta)\alpha)}{\sin\alpha}
\ge\vartheta\alpha\cot\alpha\ge\frac{\vartheta}{2}.
\end{equation*}
The first inequality follows by integrating cosine over
$[(1-\vartheta)\alpha,\alpha]$. The second uses
$\sin\alpha\le\alpha$ and $\cos\alpha\ge1/2$.
Fix $i$, put $r=b_dK^{-1/d}$, and let
$\pi_i(\bm z)=\bm z-(\bm z\cdot\bm x_i)\bm x_i$ be the orthogonal
projection onto $\bm x_i^\perp$. By \cite[proof of Lemma~3]{brv2015},
$T_i:=\pi_i(R_i)$ is convex. Projection maps $\partial R_i$ onto
$\partial T_i$, since $R_i$ lies in the open hemisphere centered at
$\bm x_i$. The inscribed cap gives $B(0,\sin r)\subset T_i$, where
$B$ denotes a Euclidean ball in $\bm x_i^\perp$.
If $\alpha:=\dist(\bm x_i,\bm z_i)>0$, \eqref{eq:brv-moving-map} and
the short-arc formula give
\begin{equation*}
 \pi_i(\bm\xi_i(p))=\lambda\pi_i(\bm z_i),\qquad
 0\le\lambda\le\frac{\sin((1-\vartheta)\alpha)}{\sin\alpha}
 \le1-\vartheta/2.
\end{equation*}
By convexity, $B(\lambda\pi_i(\bm z_i),(1-\lambda)\sin r)\subset T_i$.
Projection cannot increase distance, so
\begin{equation*}
\dist\bigl(\bm\xi_i(p),\partial R_i\bigr)\ge\frac{\vartheta}{2}
\sin\bigl(b_dK^{-1/d}\bigr),\qquad p\in\Omega_t,\ i=1,\ldots,K.
\end{equation*}
If the geodesic length is zero, the moving point is the cap center.
Since $b_dK^{-1/d}\le\lVert\mathcal R\rVert<\pi/4$ and
$\sin\theta\ge2\theta/\pi$ for $0\le\theta\le\pi/2$,
\eqref{eq:chord-geodesic} gives \eqref{eq:cell-margin} with
$\rho_d:=2\vartheta b_d/\pi^2$.
\end{proof}

We now pass from one representative per cell in \cref{thm:brv-mz} to
an arbitrary separated set. Keep $\kappa_d$ from \cref{prop:brv-partition}
and $r_d,m_d$ from \cref{thm:brv-mz}, and fix
\begin{equation}\label{eq:sampling-constants}
\begin{split}
 C_d^*&:=\frac32\sqrt{d+1},\\
 B_d&>\max\left\{1,8d^2,(4\kappa_d)^d,
 \left(\frac{2\kappa_d(m_d+2)}{r_d}\right)^d\right\}.
\end{split}
\end{equation}
These constants depend only on $d$.

\begin{lem}[Sampling a separated set]\label{lem:mz}
Let $B_d$ be as in \eqref{eq:sampling-constants}. For an integer $t\ge1$
and $\delta>0$, set
\begin{equation}\label{eq:sampling-scale}
 Q:=\max\{t^d,\delta^{-d}\},\qquad L:=\lceil B_dQ\rceil.
\end{equation}
If a finite set $P\subset\mathbb S^d$ has separation at least $\delta/2$,
then $\lvert P\rvert\le L$ and
\begin{equation}\label{eq:mz}
 \sum_{\bm z\in P}|q(\bm z)|
 \le\frac32L\int_{\mathbb S^d}|q|\dd\mu_d,
 \qquad q\in\Pi_{t+1}.
\end{equation}
The same conclusions hold for $\delta=+\infty$ if $\lvert P\rvert\le1$,
with $Q=t^d$.
\end{lem}
\begin{proof}
Put $m:=\max\{t+1,m_d+1\}$. Then $m>m_d$ and $m\le(m_d+2)t$.
Take an auxiliary convex area-regular partition $S_1,\ldots,S_L$ from
\cref{prop:brv-partition}, where $L$ is the number of cells. These cells
need not refine the $K$ cells in \cref{lem:brv}.
By \eqref{eq:sampling-constants} and \eqref{eq:sampling-scale},
\begin{equation*}
 \max_i\diam S_i\le\kappa_dL^{-1/d}<\frac{r_d}{2m},\qquad
 \kappa_dL^{-1/d}<\frac\delta4\quad(\delta<+\infty).
\end{equation*}
Also, $L>8d^2$ is in the range treated explicitly in the proof of
\cite[Proposition~1]{brv2015}.

Assign each point of $P$ to a containing cell. A cell cannot contain two
such points, so the assignment is injective and $\lvert P\rvert\le L$.
Choose representatives $\bm u_i\in S_i$ equal to the assigned points,
and arbitrary representatives in the remaining cells. For an empty or
singleton set, this works without a separation restriction.
Since $q\in\Pi_{t+1}\subset\Pi_m$, \cref{thm:brv-mz} with $\eta=1/2$ gives
\begin{equation*}
 \sum_{\bm z\in P}|q(\bm z)|
 \le\sum_{i=1}^L|q(\bm u_i)|
 \le\frac32L\int_{\mathbb S^d}|q|\dd\mu_d.
\end{equation*}
\end{proof}

\begin{lem}[Separated gradient sampling]\label{lem:sampling}
Let $t,\delta,Q,L,P$ satisfy the hypotheses and conventions of
\cref{lem:mz}, and let $C_d^*$ be as in \eqref{eq:sampling-constants}.
Then
\begin{equation}\label{eq:sample}
 \sum_{\bm z\in P}|\nabla p(\bm z)|
 \le C_d^*L\int_{\mathbb S^d}|\nabla p|\dd\mu_d,
 \qquad p\in\Pi_t.
\end{equation}
\end{lem}
\begin{proof}
By \eqref{eq:gradient}, the components $q_1,\ldots,q_{d+1}$ of
$\nabla p$ belong to $\Pi_{t+1}$. Apply \cref{lem:mz} to each component:
\begin{equation*}
 \begin{aligned}
 \sum_{\bm z\in P}|\nabla p(\bm z)|
 &\le\sum_{\ell=1}^{d+1}\sum_{\bm z\in P}|q_\ell(\bm z)|\\
 &\le\frac32L\sum_{\ell=1}^{d+1}\int_{\mathbb S^d}|q_\ell|\dd\mu_d
 \le\frac32\sqrt{d+1}\,L\int_{\mathbb S^d}|\nabla p|\dd\mu_d.
 \end{aligned}
\end{equation*}
The last step is the Cauchy-Schwarz inequality for the $d+1$ components.
\end{proof}

\subsection{Well-separated extension of a given point set}\label{sec:extension}
Let $C_d,a_d,\rho_d,\kappa_d$ be the constants in \cref{lem:brv}, and
let $B_d,C_d^*$ be fixed by \eqref{eq:sampling-constants}. Choose
\begin{equation}\label{eq:extension-constant}
 A_d>\max\left\{C_d,1,2B_d,(4\kappa_d)^d,\rho_d^d,
 \frac{2C_d^*\kappa_dB_d}{a_d}\right\}.
\end{equation}
We use these constants throughout \cref{sec:extension,sec:nested}.

\Needspace{12\baselineskip}
\begin{thm}[Extension with a prescribed number of points]\label{thm:extension}
Let $d\ge2$, let $\rho_d$ be the constant in \cref{lem:brv}, and let
$A_d$ satisfy \eqref{eq:extension-constant}. Let $t'\ge1$ be an integer,
let $X\subset\mathbb S^d$ be a finite set of distinct points, and let
$K$ be the desired number of points, an integer satisfying
\begin{equation}\label{eq:K}
 K\ge A_d\max\{(t')^d,\delta_X^{-d}\},
\end{equation}
where $\delta_X$ is defined in \eqref{eq:sep}. Then there is a
spherical $t'$-design $X'$ such that
\begin{equation}\label{eq:extension}
 X\subsetneq X',\qquad \lvert X'\rvert=K,\qquad
 \delta_{X'}\ge\rho_dK^{-1/d}.
\end{equation}
For $\lvert X\rvert\le1$, the convention $\delta_X=+\infty$ means
$\delta_X^{-d}=0$.
\end{thm}

\begin{proof}
Use \eqref{eq:sampling-scale} with degree $t'$ and $\delta=\delta_X$,
so that $Q=\max\{(t')^d,\delta_X^{-d}\}$ and
$L=\lceil B_dQ\rceil\le2B_dQ$, since $Q\ge1$ and $B_d>1$.
Since $K\ge A_d(t')^d$ and $A_d>C_d$, \cref{lem:brv} supplies the
partition $R_1,\ldots,R_K$ and maps $\bm\xi_i:\Pi_{t'}^0\to R_i$.
Its diameter $D_K$, defined in \eqref{eq:partition-diameter}, satisfies
\begin{equation*}
 D_K\le\kappa_dK^{-1/d}\le\kappa_dA_d^{-1/d}\delta_X<\delta_X/4
 \qquad(\lvert X\rvert\ge2),
\end{equation*}
since $A_d>(4\kappa_d)^d$.

\emph{Step 1: assign each prescribed point to a cell.}
For each $\bm x\in X$, choose a cell containing it. If $\bm x$ belongs
to a cell interior, choose that cell. The interiors are disjoint by
\cref{lem:partition}(i), so this rule is consistent. Fix the assignment
independently of $p$ and write
\begin{equation}\label{eq:assignment}
 \tau:X\longrightarrow\{1,\ldots,K\},\qquad
 \bm x\in R_{\tau(\bm x)},\qquad J:=\tau(X).
\end{equation}
This assignment is injective because $D_K<\delta_X$. For at most one
prescribed point, injectivity is automatic. Hence $\lvert J\rvert=\lvert X\rvert$.
We omit the maps indexed by $J$. The choice of $\tau$ ensures that no
point of $X$ lies in the interior of a retained cell, including when a
prescribed point lies on several cell boundaries.
Applying \cref{lem:mz} to $P=X$, with degree $t'$ and $\delta=\delta_X$,
gives $\lvert X\rvert\le L\le2B_dQ<A_dQ\le K$.

\emph{Step 2: bound the change in the sum.}
Let $p\in\partial\Omega_{t'}$, where $\Omega_{t'}$ is defined by
\eqref{eq:omega}. The geodesic between $\bm x$ and
$\bm\xi_{\tau(\bm x)}(p)$ lies in their convex cell. Thus
\begin{equation*}
 |p(\bm x)-p(\bm\xi_{\tau(\bm x)}(p))|
 \le D_K\max_{\bm z\in R_{\tau(\bm x)}}|\nabla p(\bm z)|.
\end{equation*}
Choose a maximizer $\bm z_{\bm x}$ in each compact assigned cell. For distinct
$\bm x,\bm y\in X$, the triangle inequality and
\eqref{eq:chord-geodesic} give
\begin{equation*}
 \|\bm z_{\bm x}-\bm z_{\bm y}\|
 \ge\delta_X-2D_K>\delta_X/2.
\end{equation*}
Apply \cref{lem:sampling} at degree $t'$ to
$P=\{\bm z_{\bm x}:\bm x\in X\}$ with $\delta=\delta_X$. Since
$\int_{\mathbb S^d}|\nabla p|\dd\mu_d=1$, we obtain
\begin{equation}\label{eq:paired}
 \left|\sum_{\bm x\in X}
 [p(\bm x)-p(\bm\xi_{\tau(\bm x)}(p))]\right|
 \le C_d^*D_KL\le C_d^*\kappa_dK^{-1/d}L.
\end{equation}
This also holds for an empty or singleton $X$. The maximizers are used
only to bound this error, so their dependence on $p$ need not be continuous.

\emph{Step 3: obtain a zero of the modified moment map.}
Use the Riesz representatives \eqref{eq:riesz} at degree $t'$ and define
\begin{equation}\label{eq:extension-map}
 F:\Pi_{t'}^0\longrightarrow\Pi_{t'}^0,\qquad
 F(p):=\sum_{i\notin J}G_{\bm\xi_i(p)}+\sum_{\bm x\in X}G_{\bm x}.
\end{equation}
The map is continuous: $J$ is fixed, the maps $\bm\xi_i$ are continuous,
and point evaluation has a continuous Riesz representative. For
$p\in\partial\Omega_{t'}$, \eqref{eq:brv-margin} and \eqref{eq:paired} give
\begin{equation}\label{eq:extension-positivity}
\begin{aligned}
 \langle p,F(p)\rangle
 &=\sum_{i=1}^Kp(\bm\xi_i(p))
   +\sum_{\bm x\in X}[p(\bm x)-p(\bm\xi_{\tau(\bm x)}(p))]\\
 &\ge K^{-1/d}\bigl(a_dK-C_d^*\kappa_dL\bigr)\\
 &\ge K^{-1/d}Q\bigl(a_dA_d-2C_d^*\kappa_dB_d\bigr)>0.
\end{aligned}
\end{equation}
\Cref{thm:degree} now gives $p_*\in\Omega_{t'}$ with $F(p_*)=0$.

\emph{Step 4: verify separation and count the points.}
By \eqref{eq:cell-margin}, each retained point $\bm\xi_i(p_*)$ is at
chordal distance at least $\rho_dK^{-1/d}$ from its cell boundary.
Since it belongs to the closed cell and has positive distance from the
boundary, it lies in the cell interior.
\Cref{lem:exit} therefore separates it by at least this distance from
every point outside the cell interior. This applies to all prescribed
points, by Step~1, and to the other retained points, by disjointness of
interiors. If $\lvert X\rvert\ge2$, the prescribed points satisfy
\begin{equation*}
 \rho_dK^{-1/d}\le\rho_dA_d^{-1/d}\delta_X<\delta_X,
\end{equation*}
because $A_d>\rho_d^d$. When $\lvert X\rvert\le1$, there are no pairs
of points in $X$ to check. Consequently, all points in
\begin{equation}\label{eq:extended-set}
 X':=X\cup\{\bm\xi_i(p_*):i\notin J\}
\end{equation}
are distinct and satisfy the separation bound in \eqref{eq:extension}.
Their number is
$\lvert X'\rvert=\lvert X\rvert+K-\lvert J\rvert=K>\lvert X\rvert$.
Finally, $F(p_*)=0$ is the moment identity \eqref{eq:moment} for $X'$ at
degree $t'$. Hence $X'$ is a spherical $t'$-design.
\end{proof}

Taking $X=\emptyset$ gives a standard well-separated spherical $t'$-design.
If $X$ is a spherical $t$-design with $t\le t'$, the theorem gives a nested
pair of degrees $t$ and $t'$.

\begin{rem}[Sharpness of the scale]\label{rem:K}
Every extension satisfying \eqref{eq:extension} necessarily has
\begin{equation*}
 \lvert X'\rvert\ge c_d^{\mathrm{sh}}(t')^d,\qquad
 \lvert X'\rvert\ge\rho_d^d\delta_X^{-d}\quad(\lvert X\rvert\ge2),
\end{equation*}
where $c_d^{\mathrm{sh}}$ is defined in \eqref{eq:weak-dgs}. The first
inequality is \cref{lem:rank}. The second follows from
$\rho_d\lvert X'\rvert^{-1/d}\le\delta_{X'}\le\delta_X$.
Thus the scale in \eqref{eq:K} is necessary up to constants depending
only on $d$. We do not claim sharp values of $A_d$ or $\rho_d$.
\end{rem}

\subsection{Nested chains and optimal-order consequences}\label{sec:nested}

\begin{proof}[Proof of \cref{thm:main}]
Let $\rho_d$ be the constant in \cref{lem:brv}, and choose $A_d$ as in
\eqref{eq:extension-constant}. Given the degrees $t_0<t_1<\cdots$, choose
the desired point counts $N_j$ recursively by
\begin{equation}\label{eq:recurrence}
 N_0:=\lceil A_dt_0^d\rceil,\qquad
 N_j:=\left\lceil A_d\max\{t_j^d,\rho_d^{-d}N_{j-1}\}\right\rceil
 \quad(j\ge1).
\end{equation}
Apply \cref{thm:extension} with $X=\emptyset$, target degree $t_0$,
and $K=N_0$. This gives $X_0$ with $N_0$ points. If $X_{j-1}$ has been
constructed, its separation satisfies
$\delta_{X_{j-1}}^{-d}\le\rho_d^{-d}N_{j-1}$.
Thus $K=N_j$ satisfies \eqref{eq:K} with prescribed set $X=X_{j-1}$
and target degree $t'=t_j$. The theorem gives the next design $X_j$,
with $\lvert X_j\rvert=N_j$, proper inclusion and the same constant
$\rho_d$, which was fixed before choosing the degree sequence.
\end{proof}

The old points keep their positions. As equal-weight quadrature rules,
$X_{j-1}$ and $X_j$ have weights $1/N_{j-1}$ and $1/N_j$, respectively.

The recurrence \eqref{eq:recurrence} is linear in the previous point count.
It need not give optimal order for a prescribed degree sequence.
The next result gives two choices of optimal-order counts when the degrees
grow sufficiently rapidly.

\begin{cor}[Optimal-order chains]\label{cor:rapid}\label{cor:common-coefficient}
Let $d\ge2$, let $\rho_d$ be the constant in \cref{lem:brv}, and let
$A_d$ satisfy \eqref{eq:extension-constant}.
\begin{enumerate}[label=\textup{(\roman*)}]
\item Choose
\begin{equation}\label{eq:rapid-ratio}
 \Lambda>\max\left\{1,
 \bigl[2A_d\max\{1,\rho_d^{-d}\}\bigr]^{1/d}\right\}.
\end{equation}
For every sequence of positive integers with $t_j\ge\Lambda t_{j-1}$,
there are strictly nested spherical $t_j$-designs $X_j$ such that
\begin{equation*}
 \lvert X_j\rvert=\lceil A_dt_j^d\rceil,
 \qquad\delta_{X_j}\ge\rho_d\lvert X_j\rvert^{-1/d}.
\end{equation*}
\item Choose an integer $C\ge A_d$ and a ratio $\Lambda>1$ with
$\Lambda^d\ge A_d\rho_d^{-d}$. For every sequence of positive integers
with $t_j\ge\Lambda t_{j-1}$, there are strictly nested spherical
$t_j$-designs $X_j$ such that
\begin{equation*}
 \lvert X_j\rvert=Ct_j^d,
 \qquad\delta_{X_j}\ge\rho_d\lvert X_j\rvert^{-1/d}.
\end{equation*}
In particular, every pair $t<t'$ with $t'/t\ge\Lambda$ admits a nested
pair with the identical coefficient $C$ in \eqref{eq:common}.
\end{enumerate}
\end{cor}
\begin{proof}
\emph{(i)} Apply \cref{thm:extension} to the empty set for the initial level.
If level $j-1$ has been constructed, then
\begin{equation*}
 \delta_{X_{j-1}}^{-d}
 \le\rho_d^{-d}\lceil A_dt_{j-1}^d\rceil
 \le2A_d\rho_d^{-d}t_{j-1}^d<t_j^d.
\end{equation*}
Therefore $K=\lceil A_dt_j^d\rceil$ satisfies \eqref{eq:K} for the
next level. The extension theorem gives $X_j$ with proper inclusion.

\emph{(ii)} The empty-set case of \cref{thm:extension} gives $X_0$ with
$Ct_0^d$ points. At the next level,
\begin{equation*}
 A_d\delta_{X_{j-1}}^{-d}
 \le A_d\rho_d^{-d}Ct_{j-1}^d\le Ct_j^d,
 \qquad A_dt_j^d\le Ct_j^d.
\end{equation*}
Thus \cref{thm:extension} applies with $K=Ct_j^d$.
\end{proof}

\begin{cor}[Pairwise optimal order]\label{cor:pairwise}
Let $d\ge2$ and let $A_d,\rho_d$ be the constants in
\cref{thm:extension}. For every pair $1\le t<t'$, there are
spherical designs $X\subsetneq X'$ of degrees $t,t'$ with
\begin{equation*}
 \begin{aligned}
 \lvert X\rvert&=\lceil A_dt^d\rceil\le2A_dt^d,\\
 \lvert X'\rvert&\le
 \bigl(A_d\max\{1,2A_d\rho_d^{-d}\}+1\bigr)(t')^d,
 \end{aligned}
\end{equation*}
and
$\delta_X\ge\rho_d\lvert X\rvert^{-1/d}$,
$\delta_{X'}\ge\rho_d\lvert X'\rvert^{-1/d}$.
In particular, a common constant depending only on $d$ can be used for
the two upper bounds on the number of points.
\end{cor}
\begin{proof}
Take $X$ from the empty-set extension at degree $t$, with
$\lvert X\rvert=\lceil A_dt^d\rceil$. Then
$\delta_X^{-d}\le2A_d\rho_d^{-d}t^d$. The integer
\begin{equation*}
 K:=\left\lceil A_d\max\{1,2A_d\rho_d^{-d}\}(t')^d\right\rceil
\end{equation*}
satisfies \eqref{eq:K}, so \cref{thm:extension} gives the required $X'$.
The ceiling adds at most $1\le(t')^d$, which gives the stated upper bound.
The selected pair may depend on both degrees. A single chain through all
consecutive degrees is not asserted.
\end{proof}

\section{Numerical experiments}\label{sec:numerics}

All experiments are conducted on the unit sphere $\mathbb S^2$.
We first describe the construction and accuracy tests, then present the
numerical results and computer-assisted certificates.

\subsection{Construction}\label{sec:method}

We use Sloan and Womersley's variational characterization of spherical
$t$-designs \cite{sloan2009}.
For $X=\{\bm x_1,\ldots,\bm x_N\}\subset\mathbb S^2$ and target degree $t$, let
\begin{equation}\label{eq:numerical-objective}
A_{N,t}(X):=\frac{4\pi}{N^2}\sum_{\ell=1}^t\sum_{m=-\ell}^{\ell}
\left|\sum_{i=1}^NY_\ell^m(\bm x_i)\right|^2,\qquad r_t:=\sqrt{A_{N,t}},
\end{equation}
where $\{Y_\ell^m\}_{m=-\ell}^{\ell}$ is an orthonormal basis of spherical
harmonics of degree $\ell$ for surface measure of mass $4\pi$.
Equivalently, $r_t$ is the Euclidean norm of the averaged nonconstant
moments in a real basis orthonormal for the probability measure $\mu_2$.
Since $A_{N,t}$ is a sum of nonnegative terms, $A_{N,t}(X)=0$ if and only if
all nonconstant spherical harmonic moments up to degree $t$ vanish,
which is equivalent to $X$ being a spherical $t$-design.

At each extension, the old points are fixed and only the added points are
optimized. We use spherical angles with a fixed global rotation to avoid
coordinate singularities at the poles, and a trust-region method with
Hessian-vector products \cite{xiao2023}.
Moment sums and derivatives are evaluated with nonequispaced fast
spherical Fourier transforms (NFSFTs), using the nonequispaced fast Fourier
transform (NFFT) library
\cite{keiner2009,graf2011,xiao2023}.
We initialize the added points with candidates from the chosen family
that are farthest from the old set.

With $\delta_X$ as in \eqref{eq:sep}, write
$\sigma(X)=\sqrt{N}\delta_X$ for the normalized separation.
For a requested separation target $\gamma>0$, we minimize
\begin{equation}\label{eq:penalized}
A_{N,t}(X)+\mu\sum_{(i,k)\in\mathcal M}
\left(\max\left\{0,1-\frac{N\|\bm x_i-\bm x_k\|^2}{(1.1\gamma)^2}\right\}\right)^3,
\end{equation}
where $\mu>0$ is the penalty weight, and $\mathcal M$ is the set of pairs
used in the penalty. Each pair contains a new point. At the initial level,
all pairs are used. Each pairwise penalty is twice continuously differentiable
and vanishes, together with its first two derivatives, when
$\|\bm x_i-\bm x_k\|\ge1.1\gamma N^{-1/2}$.
The required separation is $\delta_X\ge\gamma N^{-1/2}$, equivalently
$\sigma(X)\ge\gamma$. The initial penalty weight is $\sci{1}{-4}$ and increases
by a factor of 100 if separation fails.

The nine families of initial point sets are SP (spiral \cite{swinbank2006}), UD
(independent uniform random), GL (Gauss-Legendre tensor product), HL
(HEALPix: hierarchical equal-area isolatitude pixelation \cite{gorski2005}),
IV/CV (subdivided icosahedron/cube vertices),
EC (equal-area cube construction \cite{li2024}), EQ (recursive
equal-area partition \cite{leopardi2006}), and US (stratified random).
Independent uniform points may contain close pairs, which can make the
optimization with a separation penalty more difficult. We therefore also
use US, obtained by independently sampling one point uniformly in a
spherical cap centered at each EQ point, with angular radius
$\frac14\arccos(1-2/N)$. This retains randomness while limiting displacement
from the EQ configuration.

The large chains use the four families SP, UD, US, and EQ, with $N=(t+1)^2=\dim\Pi_t(\mathbb S^2)$.
For comparison, \eqref{eq:dgs} gives the DGS lower bound.
We also compute antipodal chains by imposing $X=-X$: every point $\bm x$
is paired with $-\bm x$. This symmetry makes all odd-degree moments vanish
\cite{womersley2018}.

\subsection{Accuracy and polynomial recovery}\label{sec:verification}

For a computed transition, let $X=\{\bm x_1,\ldots,\bm x_N\}$ have
target degree $t$, and let $X'=\{\bm x'_1,\ldots,\bm x'_{N'}\}$ have
target degree $t'$, where $t\le t'$ and $N'>N$. We write the transition as
$(t,N)\to(t',N')$ and order the inherited points first. Their maximum
displacement is
\begin{equation*}
\varepsilon(X,X'):=\max_{1\le i\le N}\|\bm x'_i-\bm x_i\|.
\end{equation*}
We set the tolerance for the residual $r_t$ to $\sci{1}{-8}$ and the
tolerances for the unit defect and displacement $\varepsilon(X,X')$ to
$\sci{1}{-12}$. We also impose $\sigma\ge\gamma$.
The unit defect is the maximum deviation of a point's
norm from one. For antipodal sets, the tolerance for the antipodal error
$a(X):=\max_{\bm x\in X}\min_{\bm y\in X}\|\bm x+\bm y\|$ is $\sci{1}{-12}$.
The mesh ratio is $\rho(X):=h_X/q_X$, where
$h_X:=\max_{\bm x\in\mathbb S^2}\dist(\bm x,X)$ is the covering radius,
computed from the convex hull, and $q_X$ is half the minimum geodesic distance.
In the tables, a dash marks an initial design with no inherited points.

Let $W$ contain
the $N'-N$ stored added points. Following the shell identity in
\cref{prop:shell}, we check these points through the old degree $t$ and
compare their count with the DGS lower bound \eqref{eq:dgs}.
Let $\bm r_t(X)$ be the averaged moment vector whose norm is $r_t$ in
\eqref{eq:numerical-objective}. When the inherited coordinates agree
exactly, $W=X'\setminus X$, and subtraction of moment sums gives
\begin{equation*}
\bm r_t(W)=\frac{N'\bm r_t(X')-N\bm r_t(X)}{N'-N}.
\end{equation*}
If $\varepsilon:=\varepsilon(X,X')\le2$, the norm of the difference between
the two sides of this identity is bounded in exact arithmetic by
\begin{equation}\label{eq:prefix-bound}
\frac{N}{N'-N}\left(\frac{t(t+1)^2(t+2)}2\right)^{1/2}
2\arcsin(\varepsilon/2).
\end{equation}
Indeed, the squared summed harmonic-gradient norm is
$\sum_{\ell=1}^t\ell(\ell+1)(2\ell+1)=t(t+1)^2(t+2)/2$.
The shell estimates combine this displacement allowance with the measured
parent and child residuals.

For polynomial recovery on $X$, let $h=\lfloor t/2\rfloor$, choose a real
orthonormal basis $\{\phi_k\}_{k=1}^{(h+1)^2}$ of $\Pi_h$ in $L^2(\mu_2)$,
and set $\Phi_{ik}=\phi_k(\bm x_i)$. A polynomial with coefficient vector
$c$ has samples $\Phi c$. Equal-weight quadrature recovers its coefficients
as $G_hc$, with recovery operator and relative error
\begin{equation}\label{eq:recovery-operator}
G_h:=\frac1N\Phi^{\mathsf T}\Phi,\qquad
\varepsilon_{\rm rec}(c):=\frac{\|G_hc-c\|_2}{\|c\|_2},\quad c\ne0.
\end{equation}
If $X$ is an exact $t$-design, then $G_h=I$: each product of two basis
functions has degree at most $2h\le t$ and is integrated exactly.

\begin{prop}[Residual bound for half-degree recovery]\label{prop:recovery}
Let $X\subset\mathbb S^2$ be a nonempty finite set, let $r_t$ be the residual in
\eqref{eq:numerical-objective}, and let $G_h$ be the operator in
\eqref{eq:recovery-operator}. For every integer $h\ge0$ with $2h\le t$,
\begin{equation}\label{eq:recovery-bound}
\|G_h-I\|_2\le\sqrt{h(h+2)}\,r_{2h}
\le\sqrt{h(h+2)}\,r_t.
\end{equation}
This bounds the exact-arithmetic recovery error for every coefficient vector.
\end{prop}
\begin{proof}
Set $D=(h+1)^2$. For $\|c\|_2=1$, let $p$ be the corresponding
polynomial, so $\int|p|^2\dd\mu_2=1$. The addition formula gives
$\|p\|_{L^\infty}^2\le D$ and hence
\begin{equation*}
q=|p|^2-1\in\Pi_{2h}^0,\qquad
\|q\|_{L^2(\mu_2)}^2=\int|p|^4\dd\mu_2-1\le D-1.
\end{equation*}
Pairing the mean-zero polynomial $q$ with the moment vector yields
$|c^*(G_h-I)c|\le r_{2h}\sqrt{D-1}$.
The Hermitian spectral characterization proves the first inequality.
The second follows by inclusion of the degree blocks. For a complex
orthonormal basis, use $G_h=N^{-1}\Phi^*\Phi$ and the same proof.
The case $h=0$ is immediate.
\end{proof}

For the 47 sets with $N\le1000$, we compute $\|G_h-I\|_2$ directly
and test coefficient recovery at $h=\lfloor t/2\rfloor\le12$.
For the 12 larger levels, with $h$ up to 200, we compute $G_hc$
in blocks without forming $G_h$. We test five vectors with independent uniform
$[0,1)$ coefficients and eight additional test vectors: two normalized random-sign
vectors, four individual harmonics and two normalized reproducing kernels.

We also report a floating-point estimate of the exact-arithmetic bound
$\beta_h:=\sqrt{h(h+2)}r_{2h}$ from \cref{prop:recovery}.

\subsection{Numerical results}\label{sec:results}

\begin{figure}[!htbp]\centering
\includegraphics[width=\textwidth]{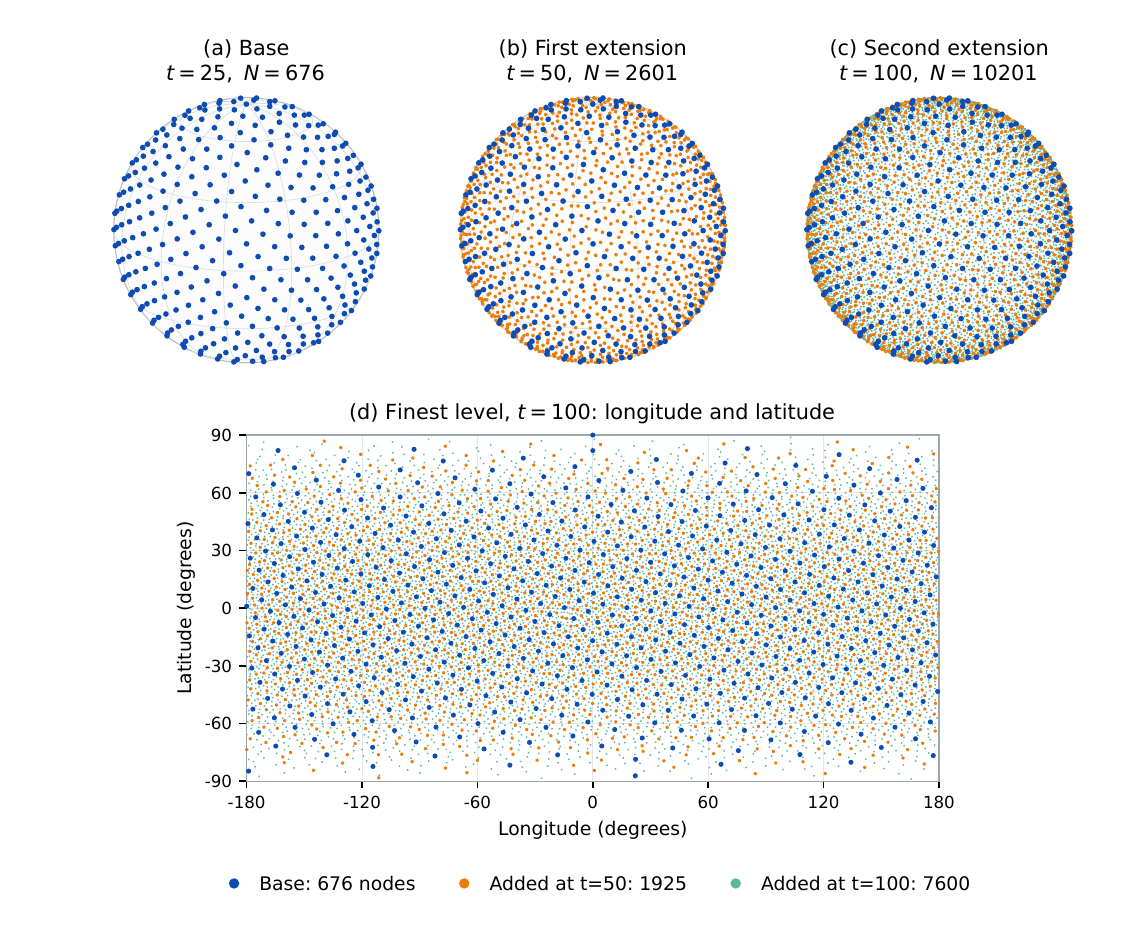}
\caption{Well-separated numerical nested SP designs. The base has
$(t,N)=(25,676)$ (blue), the next level has $(50,2601)$ with 1925 added
nodes (orange), and the third has $(100,10201)$ with 7600 further nodes
(green). The bottom panel maps the finest level in longitude and latitude.
The measured normalized chordal separations are 2.9911590, 2.1999992,
and 2.1999994, respectively. The maximum inherited displacement across
these levels is below $\sci{3.56}{-15}$.}
\label{fig:nested-sp}
\end{figure}

\begin{figure}[!htbp]\centering
\includegraphics[width=\textwidth]{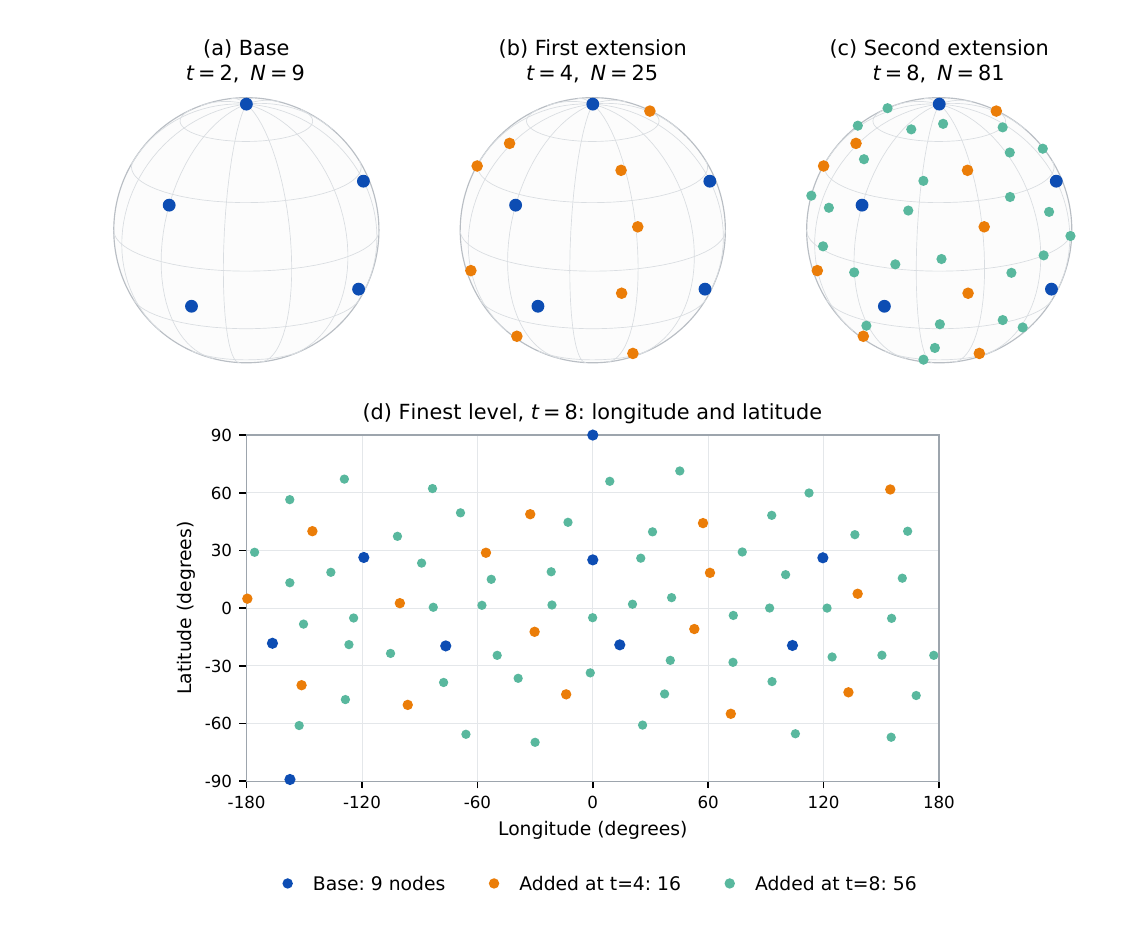}
\caption{Original small EQ chain. The base has $t=2$ and $N=9$ (blue).
The level $t=4$ adds 16 orange nodes, giving 25, and $t=8$ adds
56 green nodes, giving 81. The measured normalized chordal separations
are 2.3564652, 2.1999962, and 2.1999934. Inherited displacement is below
$\sci{7.11}{-15}$. \Cref{prop:certificate} certifies a nearby exact nested chain.}
\label{fig:nested-eq}
\end{figure}

\begin{figure}[!htbp]\centering
\includegraphics[width=\textwidth]{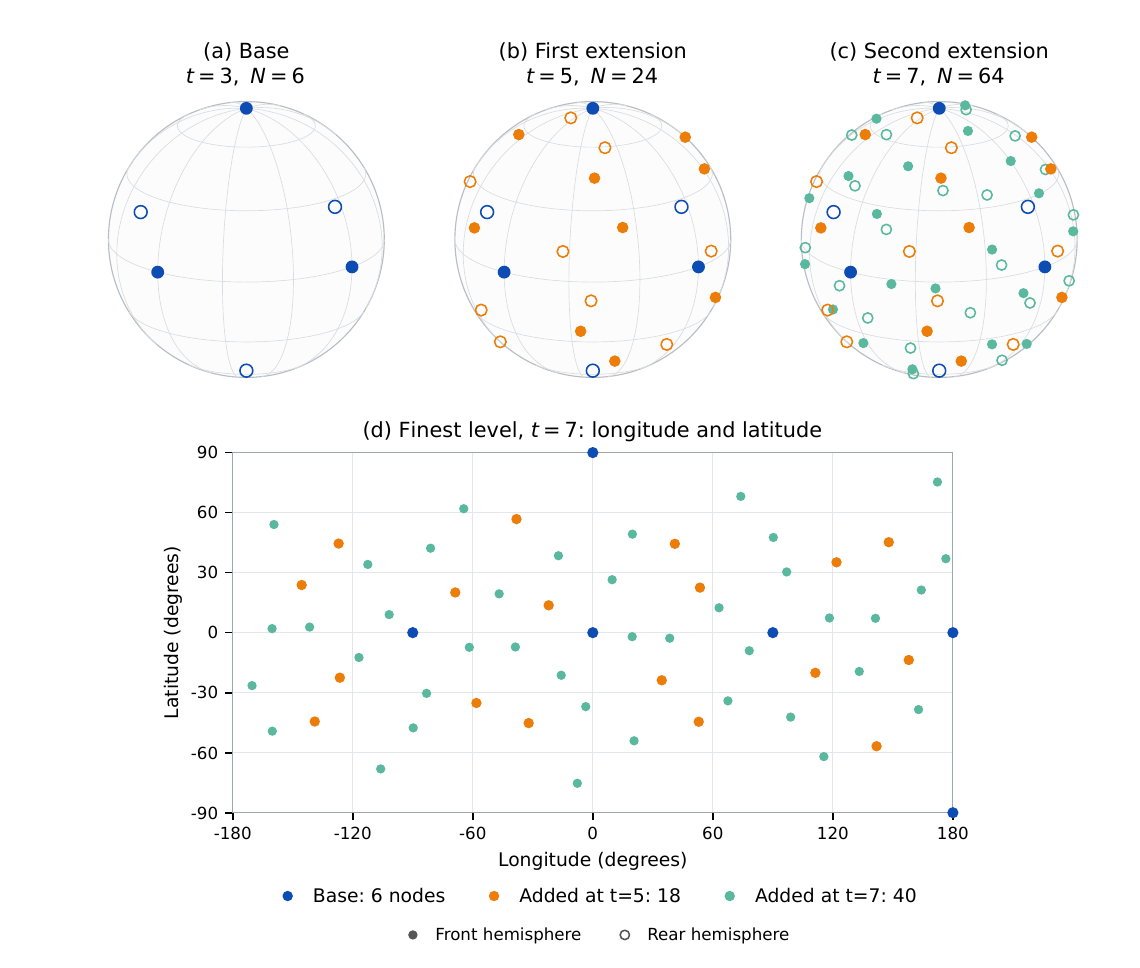}
\caption{Antipodal nested EQ designs with $(t,N)=(3,6),(5,24),(7,64)$.
The 6 initial nodes are blue, the 18 nodes added at $t=5$ are orange,
and the 40 nodes added at $t=7$ are green. Antipodal partners have the
same color. Filled and hollow markers in the sphere views indicate the
front and rear hemispheres, respectively. The bottom panel shows all 64
nodes of the finest level.}
\label{fig:nested-antipodal}
\end{figure}

\begin{figure}[!htbp]\centering
\includegraphics[width=\textwidth]{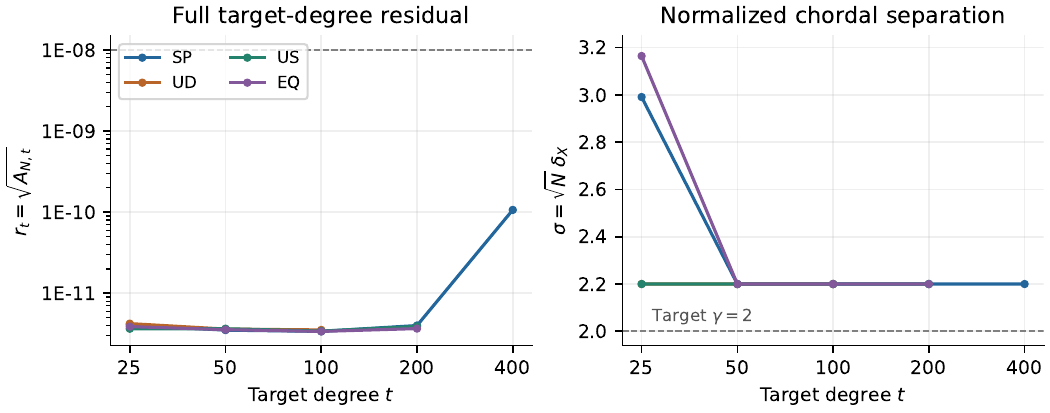}
\caption{Full-degree moment residuals and normalized separation of the
large chains. Dashed lines indicate the numerical acceptance
thresholds $r_t=\sci{1}{-8}$ and $\sigma=2$.}\label{fig:large}
\end{figure}

\Cref{fig:nested-sp,fig:nested-eq,fig:nested-antipodal} show the inherited nodes and the two
added shells in fixed colors.\footnote{The computations used MATLAB R2025b on
an Apple M3 Max with 16 cores and 48 GB memory, NFFT 3.5.3, and eight OpenMP
threads per MATLAB process.} Sphere views show the front hemisphere, with
rear-hemisphere points added as hollow markers in the antipodal example.
The longitude-latitude panels show all points of the finest level.
The SP view uses degrees 25, 50 and 100 to keep the shells visible.
\Cref{tab:large,tab:recovery,fig:large} report the result for $t=400$.

\Cref{tab:additional-chains} in Appendix~\ref{sec:additional-numerics}
gives all levels of the original EQ chain, the two-level pairs and the
antipodal chains. For the original EQ chain, $\|G_h-I\|_2$ is approximately
$\sci{1.58}{-15}$, $\sci{8.92}{-12}$ and $\sci{7.42}{-12}$
for $h=1,2,4$, respectively.

The initial levels of the two-level pairs were computed without a
separation penalty and checked afterwards. At the finest antipodal level
$(t,N)=(7,64)$, all eight families have $a(X)<\sci{1.5}{-15}$.

\Cref{tab:large,fig:large} show the higher-degree chains with $\gamma=2$.
Their normalized separation stays close to
$1.1\gamma=2.2$, apart from the more separated SP and EQ base levels.
\begin{table}[!htbp]\centering\small
\setlength{\tabcolsep}{5pt}
\caption{Large numerical nested designs with $\gamma=2$ and $N=(t+1)^2$.
Within each family, every level after the first extends the preceding row.
The columns give residual $r_t$, normalized separation $\sigma(X)$, mesh ratio
$\rho(X)$ and displacement $\varepsilon(X,X')$. Residuals are evaluated
through the full target degree. The last column is the maximum relative recovery
error over five random polynomials of degree $h=\lfloor t/2\rfloor$ with
independent uniform $[0,1)$ coefficients.}\label{tab:large}
\begin{tabular}{@{}lrrrrrrr@{}}
\toprule
Family & $t$ & $N$ & $r_t$ & $\sigma(X)$ & $\rho(X)$ & $\varepsilon(X,X')$ & $\max_k\varepsilon_{\rm rec}(c_k)$\\
\midrule
SP & 25 & 676 & $\sci{4.08}{-12}$ & 2.9911590 & 1.741 & --- & $\sci{1.65}{-12}$\\
 & 50 & 2601 & $\sci{3.51}{-12}$ & 2.1999992 & 2.984 & $\sci{2.23}{-15}$ & $\sci{1.25}{-12}$\\
 & 100 & 10201 & $\sci{3.39}{-12}$ & 2.1999994 & 3.014 & $\sci{3.56}{-15}$ & $\sci{1.30}{-12}$\\
 & 200 & 40401 & $\sci{4.01}{-12}$ & 2.1999966 & 3.037 & $\sci{6.81}{-15}$ & $\sci{1.83}{-12}$\\
 & 400 & 160801 & $\sci{1.07}{-10}$ & 2.1999992 & 3.135 & $\sci{2.44}{-14}$ & $\sci{2.52}{-11}$\\
\midrule
UD & 25 & 676 & $\sci{4.23}{-12}$ & 2.1999998 & 3.101 & --- & $\sci{1.65}{-12}$\\
 & 50 & 2601 & $\sci{3.62}{-12}$ & 2.1999987 & 3.009 & $\sci{1.29}{-14}$ & $\sci{1.55}{-12}$\\
 & 100 & 10201 & $\sci{3.54}{-12}$ & 2.1999993 & 3.061 & $\sci{1.61}{-14}$ & $\sci{1.22}{-12}$\\
\midrule
US & 25 & 676 & $\sci{3.66}{-12}$ & 2.1999999 & 2.645 & --- & $\sci{1.33}{-12}$\\
 & 50 & 2601 & $\sci{3.66}{-12}$ & 2.1999996 & 2.984 & $\sci{1.26}{-15}$ & $\sci{1.36}{-12}$\\
 & 100 & 10201 & $\sci{3.42}{-12}$ & 2.1999996 & 2.977 & $\sci{3.66}{-15}$ & $\sci{1.25}{-12}$\\
 & 200 & 40401 & $\sci{3.91}{-12}$ & 2.1999997 & 3.096 & $\sci{4.77}{-15}$ & $\sci{1.30}{-12}$\\
\midrule
EQ & 25 & 676 & $\sci{3.88}{-12}$ & 3.1646528 & 1.618 & --- & $\sci{1.61}{-12}$\\
 & 50 & 2601 & $\sci{3.56}{-12}$ & 2.1999995 & 2.973 & $\sci{3.00}{-13}$ & $\sci{1.55}{-12}$\\
 & 100 & 10201 & $\sci{3.39}{-12}$ & 2.1999994 & 3.087 & $\sci{1.61}{-15}$ & $\sci{1.36}{-12}$\\
 & 200 & 40401 & $\sci{3.67}{-12}$ & 2.1999997 & 3.006 & $\sci{4.27}{-15}$ & $\sci{1.31}{-12}$\\
\bottomrule
\end{tabular}
\space
\end{table}

The SP family reaches $t=400$ with $N=(t+1)^2=160801$ after 620
iterations, taking approximately 13.9 hours.

\Cref{tab:recovery} reports the recovery errors. For the SP family at
$t=400$, the largest tested error is $\sci{1.43}{-10}$, compared with
the bound estimate $\beta_{200}=\sci{2.14}{-8}$.

\begin{table}[!htbp]\centering\small
\setlength{\tabcolsep}{5pt}
\caption{Relative coefficient recovery errors $\varepsilon_{\rm rec}$ at
$h=\lfloor t/2\rfloor$. The minimum and maximum are over five random polynomials with uniform
$[0,1)$ coefficients. The next column gives the maximum over the eight
additional test polynomials described in \cref{sec:verification}.
The final column gives an estimate of the bound
$\beta_h=\sqrt{h(h+2)}r_{2h}$ from \cref{prop:recovery}.}\label{tab:recovery}
\begin{tabular}{@{}lrrrrrr@{}}
\toprule
Family & $t$ & $h$ & \multicolumn{2}{c}{Random polynomials (5)} & Additional tests (8) & $\beta_h$\\
\cmidrule(lr){4-5}
 & & & Min. & Max. & Max. &\\
\midrule
SP & 50 & 25 & $\sci{1.20}{-12}$ & $\sci{1.25}{-12}$ & $\sci{1.80}{-12}$ & $\sci{9.12}{-11}$\\
 & 100 & 50 & $\sci{1.27}{-12}$ & $\sci{1.30}{-12}$ & $\sci{1.72}{-12}$ & $\sci{1.73}{-10}$\\
 & 200 & 100 & $\sci{1.79}{-12}$ & $\sci{1.83}{-12}$ & $\sci{2.87}{-12}$ & $\sci{4.05}{-10}$\\
 & 400 & 200 & $\sci{1.51}{-11}$ & $\sci{2.52}{-11}$ & $\sci{1.43}{-10}$ & $\sci{2.14}{-8}$\\
\midrule
UD & 50 & 25 & $\sci{1.43}{-12}$ & $\sci{1.55}{-12}$ & $\sci{2.09}{-12}$ & $\sci{9.41}{-11}$\\
 & 100 & 50 & $\sci{1.17}{-12}$ & $\sci{1.22}{-12}$ & $\sci{1.98}{-12}$ & $\sci{1.80}{-10}$\\
\midrule
US & 50 & 25 & $\sci{1.27}{-12}$ & $\sci{1.36}{-12}$ & $\sci{2.34}{-12}$ & $\sci{9.51}{-11}$\\
 & 100 & 50 & $\sci{1.22}{-12}$ & $\sci{1.25}{-12}$ & $\sci{1.85}{-12}$ & $\sci{1.74}{-10}$\\
 & 200 & 100 & $\sci{1.19}{-12}$ & $\sci{1.30}{-12}$ & $\sci{2.54}{-12}$ & $\sci{3.95}{-10}$\\
\midrule
EQ & 50 & 25 & $\sci{1.41}{-12}$ & $\sci{1.55}{-12}$ & $\sci{1.78}{-12}$ & $\sci{9.26}{-11}$\\
 & 100 & 50 & $\sci{1.35}{-12}$ & $\sci{1.36}{-12}$ & $\sci{1.82}{-12}$ & $\sci{1.73}{-10}$\\
 & 200 & 100 & $\sci{1.29}{-12}$ & $\sci{1.31}{-12}$ & $\sci{3.03}{-12}$ & $\sci{3.71}{-10}$\\
\bottomrule
\end{tabular}
\space
\end{table}

\subsection{Computer-assisted certification}\label{sec:certificate}

For standard designs, computational existence proofs were developed by
Chen and Womersley \cite{chenwomersley2006} and Chen, Frommer, and Lang
\cite{chen2011}. We impose the moment equations jointly to preserve nesting.
The interval arithmetic library Arb \cite{johansson2017arb} encloses these
equations, their derivatives and pairwise distances, including rounding errors.

\Needspace{8\baselineskip}
\begin{prop}[Certified finite EQ chain]\label{prop:certificate}
There exist exact spherical designs
\begin{equation*}
X_0\subsetneq X_1\subsetneq X_2\subset\mathbb S^2,
\qquad(t_j,|X_j|)=(2,9),(4,25),(8,81),
\end{equation*}
with $\sqrt{|X_j|}\delta_{X_j}>2$ at every level. Each point is within
$\sci{2.26}{-11}$ of the corresponding point of the original stored
level.
\end{prop}
\begin{proof}[Computer-assisted proof]
A single array with $N=81$ supplies all three prefixes. For each point use
a fixed stereographic chart
\begin{equation*}
\chi_s(u,v)=\frac{(2u,2v,s(1-u^2-v^2))}{1+u^2+v^2},\qquad s\in\{-1,1\}.
\end{equation*}
Its squared norm is identically one. At each level the nonconstant
monomials $x^ay^bz^c$ with $c\le1$ and $a+b+c\le t$ form a complete
moment test: replacing $z^2$ by $1-x^2-y^2$ spans all restricted
polynomials. Their exact spherical means are rational (zero for any
odd exponent, otherwise $(a-1)!!(b-1)!!(c-1)!!/(a+b+c+1)!!$).
There are $8+24+80=112$ equations. After fixing the global rotation,
column-pivoted QR factorization of the moment Jacobian (the matrix of first
derivatives) selects 112 free coordinate parameters. The remaining parameters
are fixed at dyadic rational values (integers divided by powers of two),
giving a square system with 112 equations and 112 unknowns.

Let $F:\mathbb R^{112}\to\mathbb R^{112}$ be that system, let $x_0$
be the exact dyadic center, and set $B=x_0+[-r,r]^{112}$,
$r=2^{-40}$. Choose a fixed matrix $R$ with dyadic entries approximating
$DF(x_0)^{-1}$. Outward-rounded Arb arithmetic verifies
\begin{equation*}
\sup_{x\in B}\|I-RDF(x)\|_\infty\le q<\sci{1.11}{-7},
\quad \|RF(x_0)\|_\infty\le\eta<\sci{1.1}{-53},
\quad\eta+qr<r.
\end{equation*}
The derivative bound $\|I-RDF(x_0)\|_\infty<1$ implies that
$RDF(x_0)$, and hence the square matrix $R$, is nonsingular.
Thus $T(x)=x-RF(x)$ maps $B$ into itself and is a contraction. Its
fixed point satisfies $F(x)=0$, proving exact moments for all prefixes
with shared variables. Interval pairwise-distance evaluation throughout
the box gives normalized separation greater than $2.35646$, $2.19999$,
and $2.19999$ for the three levels. Counts strictly increase, so nesting
is proper. Evaluating the stored angles with interval arithmetic gives
the stated distance bound.
\end{proof}

\Cref{tab:certificates} lists the certified chains and four separately
certified standard designs from the SP, UD, US and EQ families.

\begin{table}[!htbp]\centering\small
\setlength{\tabcolsep}{5pt}
\caption{Interval certificates for 17 nested chains and four standard designs,
covering 47 levels. Arrows indicate the levels certified jointly.
The chains $(3,6)\to(5,24)\to(7,64)$ are antipodal.
``Number'' counts the configurations in each row. The normalized separation
bound $\sigma$ holds at every level, and every certified point lies within
$\sci{4}{-9}$ of its stored counterpart.}\label{tab:certificates}
\begin{tabular}{@{}lllrr@{}}
\toprule
Type & Family & $(t,N)$ & Number & $\sigma$\\
\midrule
Nested & EQ & $(2,9)\to(4,25)\to(8,81)$ & 1 & $>2$\\
\addlinespace
 & SP, UD, EQ & $(2,9)\to(4,25)$ & 3 & $>1$\\
 & GL & $(1,8)\to(3,18)$ & 1 & $>1$\\
 & HL & $(2,12)\to(5,48)$ & 1 & $>1$\\
 & IV & $(2,12)\to(5,42)$ & 1 & $>1$\\
 & CV & $(1,8)\to(4,26)$ & 1 & $>1$\\
 & EC & $(8,96)\to(18,384)$ & 1 & $>1$\\
\addlinespace
 & \shortstack[l]{SP, UD, GL, HL,\\IV, CV, EC, EQ} & $(3,6)\to(5,24)\to(7,64)$ & 8 & $>1$\\
\midrule
Standard & SP, UD, US, EQ & $(25,676)$ & 4 & $>2$\\
\bottomrule
\end{tabular}
\space
\end{table}

For the two-level pairs, we again use one array with the inherited points
shared between levels, together with QR factorization and the interval test.
The antipodal bases are exact six-point coordinate octahedra, checked by
rational arithmetic. The conditions for $t=5$ and $t=7$ form a joint
41-equation system.

\section{Conclusions}\label{sec:conclusion}

In this paper, we have shown that nested spherical designs on $\mathbb S^d$, $d\ge2$,
can be chosen uniformly well-separated. The main step extends a prescribed
finite set $X$ to a spherical $t'$-design $X'$ with exactly $K$ points
whenever $K\ge A_d\max\{(t')^d,\delta_X^{-d}\}$, with $A_d$ chosen in
\eqref{eq:extension-constant}. The proof uses the BRV construction and
estimates the difference between each evaluation at a point of $X$ and
the moving evaluation it replaces. Iteration gives optimal-order separated
chains for sufficiently rapid geometric degree growth, and optimal-order
well-separated pairs for arbitrary degrees $t<t'$.

The shell identity gives a necessary growth condition for strict chains
and clarifies the distinction between common exact coefficients and common
upper bounds. For sufficiently separated degrees,
\cref{cor:common-coefficient}(ii) gives nested designs with an identical exact
coefficient.

Several questions remain. For a prescribed degree-doubling sequence $t_j = 2^j t_0$ on $\mathbb S^2$, it remains open whether there exists an infinite, uniformly well-separated nested chain with exactly $(t_j + 1)^2$ points at every level. It remains to determine whether the necessary shell growth
condition is sufficient for optimal-order separated chains and whether an
extension construction can preserve antipodal symmetry.

In numerical results, we minimize $A_{N,t}$ with a separation penalty by a trust-region method to
compute well-separated numerical nested designs from 9 families of
initial point sets. The spiral chain reaches degree $400$ with $N=160801$
points. Direct evaluation checks the moments and polynomial recovery.
Joint interval contraction tests prove the existence of $17$ nearby exact
nested chains and four standard designs with $t=25$ and $N=676$. These certificates
cover $47$ levels.

\FloatBarrier
\begingroup
\interlinepenalty=10000
\bibliographystyle{siamplain}
\bibliography{references}
\endgroup

\appendix
\numberwithin{table}{section}
\renewcommand{\theHtable}{\thesection.\arabic{table}}
\phantomsection
\section{Additional numerical results}
\makeatletter
\def\@currentlabelname{Additional numerical results}
\makeatother
\label{sec:additional-numerics}

\begingroup\small
\setlength{\tabcolsep}{4.5pt}
\setlength{\LTcapwidth}{\textwidth}
\begin{longtable}{@{}llrrrrrrr@{}}
\caption{Original EQ chain, two-level pairs and antipodal chains.
The separation target is $\gamma=2$ for the original EQ chain and
$\gamma=1$ for the two-level extensions and antipodal chains.
Within each family block, every level after the first extends the preceding row. The columns give residual $r_t$,
normalized separation $\sigma(X)$, mesh ratio $\rho(X)$ and displacement
$\varepsilon(X,X')$. A dash marks an initial design. Residuals $r_t$ are evaluated
through the full target degree. The last column is the maximum relative recovery
error over five random polynomials of degree $h=\lfloor t/2\rfloor$ with
independent uniform $[0,1)$ coefficients.}\label{tab:additional-chains}\\
\toprule
Family & Type & $t$ & $N$ & $r_t$ &
$\sigma(X)$ & $\rho(X)$ &
$\varepsilon(X,X')$ & $\max_k\varepsilon_{\rm rec}(c_k)$\\
\midrule
\endfirsthead
\multicolumn{9}{c}{\textsc{\tablename~\thetable}\ (continued)}\\
\toprule
Family & Type & $t$ & $N$ & $r_t$ &
$\sigma(X)$ & $\rho(X)$ &
$\varepsilon(X,X')$ & $\max_k\varepsilon_{\rm rec}(c_k)$\\
\midrule
\endhead
\midrule
\multicolumn{9}{r}{Continued on the next page}\\
\endfoot
\bottomrule
\endlastfoot
EQ & Original EQ & 2 & 9 & $\sci{1.86}{-15}$ & 2.3564652 & 2.429 & --- & $\sci{1.45}{-15}$\\*
 &  & 4 & 25 & $\sci{1.02}{-11}$ & 2.1999962 & 2.775 & $\sci{7.11}{-15}$ & $\sci{5.97}{-12}$\\*
 &  & 8 & 81 & $\sci{7.23}{-12}$ & 2.1999934 & 2.684 & $\sci{6.52}{-16}$ & $\sci{4.01}{-12}$\\
\midrule
SP & Two-level & 2 & 9 & $\sci{3.38}{-16}$ & 2.9893634 & 1.676 & --- & $\sci{5.09}{-16}$\\*
 &  & 4 & 25 & $\sci{9.35}{-12}$ & 1.9485610 & 2.950 & $\sci{5.55}{-16}$ & $\sci{4.12}{-12}$\\
\midrule
UD & Two-level & 2 & 9 & $\sci{6.55}{-16}$ & 1.8724058 & 2.987 & --- & $\sci{6.63}{-16}$\\*
 &  & 4 & 25 & $\sci{1.00}{-11}$ & 2.0156293 & 2.737 & $\sci{8.95}{-16}$ & $\sci{7.60}{-12}$\\
\midrule
GL & Two-level & 1 & 8 & $\sci{2.41}{-16}$ & 3.2659863 & 1.552 & --- & $\sci{2.17}{-16}$\\*
 &  & 3 & 18 & $\sci{4.30}{-12}$ & 2.0855485 & 2.744 & $\sci{4.61}{-16}$ & $\sci{3.40}{-12}$\\
\midrule
HL & Two-level & 2 & 12 & $\sci{2.95}{-16}$ & 2.2281540 & 2.666 & --- & $\sci{2.44}{-16}$\\*
 &  & 5 & 48 & $\sci{5.54}{-12}$ & 1.0999999 & 5.695 & $\sci{4.48}{-16}$ & $\sci{2.47}{-12}$\\
\midrule
IV & Two-level & 2 & 12 & $\sci{3.44}{-16}$ & 3.6423720 & 1.178 & --- & $\sci{3.96}{-16}$\\*
 &  & 5 & 42 & $\sci{4.75}{-12}$ & 3.5419390 & 1.318 & $\sci{8.90}{-16}$ & $\sci{4.50}{-12}$\\
\midrule
CV & Two-level & 1 & 8 & $\sci{3.10}{-16}$ & 3.2659863 & 1.552 & --- & $\sci{2.17}{-16}$\\*
 &  & 4 & 26 & $\sci{1.16}{-11}$ & 2.2240709 & 2.469 & $\sci{1.76}{-16}$ & $\sci{5.57}{-12}$\\
\midrule
EC & Two-level & 8 & 96 & $\sci{5.55}{-12}$ & 2.2306781 & 2.538 & --- & $\sci{2.02}{-12}$\\*
 &  & 18 & 384 & $\sci{3.77}{-12}$ & 1.1000000 & 5.873 & $\sci{9.81}{-16}$ & $\sci{1.59}{-12}$\\
\midrule
EQ & Two-level & 2 & 9 & $\sci{1.86}{-15}$ & 2.3564652 & 2.429 & --- & $\sci{1.45}{-15}$\\*
 &  & 4 & 25 & $\sci{1.01}{-11}$ & 1.0999982 & 5.685 & $\sci{7.11}{-15}$ & $\sci{6.48}{-12}$\\
\midrule
SP & Antipodal & 3 & 6 & $\sci{1.55}{-11}$ & 3.4641016 & 1.216 & --- & $\sci{1.10}{-11}$\\*
 &  & 5 & 24 & $\sci{1.48}{-11}$ & 2.9429137 & 1.784 & $\sci{8.88}{-16}$ & $\sci{8.08}{-12}$\\*
 &  & 7 & 64 & $\sci{1.04}{-11}$ & 1.5028247 & 4.261 & $\sci{3.55}{-16}$ & $\sci{5.25}{-12}$\\
\midrule
UD & Antipodal & 3 & 6 & $\sci{1.11}{-13}$ & 3.4641016 & 1.216 & --- & $\sci{6.83}{-14}$\\*
 &  & 5 & 24 & $\sci{1.17}{-11}$ & 2.1512857 & 2.579 & $\sci{8.88}{-16}$ & $\sci{5.64}{-12}$\\*
 &  & 7 & 64 & $\sci{7.32}{-12}$ & 1.0999999 & 5.967 & $\sci{4.71}{-16}$ & $\sci{3.83}{-12}$\\
\midrule
GL & Antipodal & 3 & 6 & $\sci{6.67}{-11}$ & 3.4641016 & 1.216 & --- & $\sci{4.97}{-11}$\\*
 &  & 5 & 24 & $\sci{4.66}{-11}$ & 2.6922543 & 1.940 & $\sci{0.00}{0}$ & $\sci{2.83}{-11}$\\*
 &  & 7 & 64 & $\sci{3.45}{-11}$ & 1.5165701 & 4.019 & $\sci{4.00}{-16}$ & $\sci{2.25}{-11}$\\
\midrule
HL & Antipodal & 3 & 6 & $\sci{8.47}{-11}$ & 3.4641016 & 1.216 & --- & $\sci{6.12}{-11}$\\*
 &  & 5 & 24 & $\sci{6.09}{-11}$ & 2.8941535 & 1.881 & $\sci{8.88}{-16}$ & $\sci{3.72}{-11}$\\*
 &  & 7 & 64 & $\sci{4.30}{-11}$ & 1.7494453 & 3.468 & $\sci{2.99}{-16}$ & $\sci{2.74}{-11}$\\
\midrule
IV & Antipodal & 3 & 6 & $\sci{2.88}{-9}$ & 3.4641016 & 1.216 & --- & $\sci{1.85}{-9}$\\*
 &  & 5 & 24 & $\sci{1.90}{-9}$ & 2.0182397 & 2.771 & $\sci{0.00}{0}$ & $\sci{7.21}{-10}$\\*
 &  & 7 & 64 & $\sci{1.35}{-9}$ & 1.7674291 & 3.268 & $\sci{2.36}{-16}$ & $\sci{4.48}{-10}$\\
\midrule
CV & Antipodal & 3 & 6 & $\sci{6.67}{-11}$ & 3.4641016 & 1.216 & --- & $\sci{4.97}{-11}$\\*
 &  & 5 & 24 & $\sci{4.45}{-11}$ & 2.6716277 & 2.092 & $\sci{0.00}{0}$ & $\sci{2.72}{-11}$\\*
 &  & 7 & 64 & $\sci{3.17}{-11}$ & 1.0999999 & 5.775 & $\sci{4.00}{-16}$ & $\sci{1.87}{-11}$\\
\midrule
EC & Antipodal & 3 & 6 & $\sci{4.76}{-9}$ & 3.4641016 & 1.216 & --- & $\sci{3.32}{-9}$\\*
 &  & 5 & 24 & $\sci{3.15}{-9}$ & 2.8311882 & 1.817 & $\sci{8.88}{-16}$ & $\sci{1.36}{-9}$\\*
 &  & 7 & 64 & $\sci{2.24}{-9}$ & 1.5464896 & 3.930 & $\sci{7.30}{-16}$ & $\sci{9.74}{-10}$\\
\midrule
EQ & Antipodal & 3 & 6 & $\sci{6.55}{-16}$ & 3.4641016 & 1.216 & --- & $\sci{3.34}{-16}$\\*
 &  & 5 & 24 & $\sci{9.75}{-12}$ & 1.8864257 & 2.870 & $\sci{0.00}{0}$ & $\sci{5.27}{-12}$\\*
 &  & 7 & 64 & $\sci{6.74}{-12}$ & 1.8926605 & 3.346 & $\sci{7.85}{-16}$ & $\sci{3.08}{-12}$\\
\end{longtable}
\endgroup

\end{document}